\documentclass[final,3p,times]{elsarticle}
\usepackage[T1]{fontenc}
\usepackage[utf8]{inputenc}
\usepackage{microtype}
\usepackage{amsmath,amssymb,mathtools,bm,amsthm}
\usepackage{booktabs,longtable,tabularx,array,needspace,enumitem}
\usepackage{xcolor,pgfplots,xurl}
\usepgfplotslibrary{groupplots}
\usetikzlibrary{positioning,arrows.meta}
\pgfplotsset{compat=1.18,fullgrid/.style={thick,orange!85!black,mark=square,mark size=1.5pt},sparsegrid/.style={thick,blue!70!black,mark=o,mark size=1.5pt}}
\pgfplotsset{insetlegend/.style={legend cell align=left,
  legend style={font=\scriptsize,fill=white,draw=black!45,line width=.25pt,
    inner xsep=2pt,inner ysep=1pt}}}
\usepackage[unicode,hypertexnames=false,colorlinks=true,linkcolor=blue!42!black,citecolor=blue!42!black,urlcolor=blue!45!black]{hyperref}
\usepackage[section]{placeins}
\hypersetup{pdftitle={A fast prewavelet method for the integral fractional Laplacian},pdfauthor={Yihanqi Hu and Yuwen Li}}
\newcolumntype{Y}{>{\raggedright\arraybackslash}X}
\newtheorem{theorem}{Theorem}[section]
\newtheorem{proposition}[theorem]{Proposition}
\newtheorem{lemma}[theorem]{Lemma}

\theoremstyle{remark}

\newcommand{\norm}[1]{\left\lVert#1\right\rVert}
\numberwithin{equation}{section}
\numberwithin{figure}{section}
\numberwithin{table}{section}
\begin{document}
\begin{frontmatter}
\title{A fast prewavelet method for the integral fractional Laplacian}
\author[1]{Yihanqi Hu}
\ead{huyihanqi@zju.edu.cn}
\author[1]{Yuwen Li\corref{corresponding}}
\ead{liyuwen@zju.edu.cn}
\cortext[corresponding]{Corresponding author.}
\affiliation[1]{
    organization={School of Mathematical Sciences, Zhejiang University},
    addressline={866 Yuhangtang Road},
    citysep={},
    city={Hangzhou},
    postcode={310058},
    state={Zhejiang},
    country={People's Republic of China}
}
\begin{abstract}
We develop a fast matrix-free prewavelet finite element method
for the integral fractional Laplacian on full and sparse Cartesian grids. Our starting point is Stinga's heat semigroup formula for the fractional Laplacian. Since the heat kernel is a product of one-dimensional Gaussians, the stiffness entries can be computed from one-dimensional heat kernel pairings. Prewavelet basis improves the conditioning of stiffness matrix and reduces the number of preconditioned conjugate gradient iterations. On full grids, we accelerate matrix-vector products with the FFT. On sparse grids, the two vanishing moments of
interior prewavelets cause far-field interactions to decay rapidly. We exploit this decay to screen pairs of basis functions
geometrically before quadrature. Pairs related by a common translation
share one stencil coefficient. We apply the compressed matrix directly
in prewavelet coordinates. On the unit box, we prove that stencil
storage and work per matrix-vector product are both \(O(N)\) for
\(N\) sparse-grid unknowns at fixed dimension and screening parameters. In representative tests at \(s=1/2\), the sparse-grid
solver uses fewer degrees of freedom than the full-grid FFT solver
at comparable relative \(L^2\) accuracy. The speedups for setup and
one solve combined are \(11.6\times\) on the square, \(16.2\times\)
on the L-shaped domain and \(4.8\times\) on the cube. A separate experiment on the five-dimensional unit ball
combines spherical harmonics with radial Fourier--Mellin quadrature on a polar sparse grid.
\end{abstract}
\begin{keyword}
integral fractional Laplacian \sep prewavelets \sep finite element method \sep sparse grids \sep heat semigroup \sep matrix-free methods
\end{keyword}
\end{frontmatter}
\section{Introduction}\label{sec:intro}
The integral fractional Laplacian \((-\Delta)^s\), \(0<s<1\),
is associated with an isotropic \(2s\)-stable process.
This process can leave a bounded domain in a single jump
from any interior point~\cite{bogdan1997}. For a particle starting at \(x\), the mean exit time
\(u(x)\) satisfies \((-\Delta)^s u=1\) in the domain and \(u=0\)
on its complement~\cite[Theorem~6.1]{kyprianou-exit}. The long-range interactions from fractional Laplacian affects the 
finite element stiffness matrix.
Take two nodal hats with disjoint supports.
The corresponding stiffness entry vanishes for the classical Laplacian
and is strictly negative for the integral fractional Laplacian,
however far apart the supports lie.
For \(N\) unknowns, the resulting dense matrix requires \(O(N^2)\)
storage, and a direct matrix-vector product costs \(O(N^2)\) operations.

On a uniform Cartesian grid we can obtain all the interior nodal hats by translating a single tensor-product hat. The stiffness entry for two such hats depends only on their relative displacement. A matrix-vector product therefore amounts to a discrete convolution and takes \(O(N\log N)\) operations with the fast Fourier transform (FFT)~\cite{yang-q1,rectangular}. This still involves all \(N\) unknowns. In \(d\) dimensions each uniform refinement multiplies \(N\) by about \(2^d\).

Sparse grids reduce the number of unknowns by allowing fewer combinations of levels across coordinate directions~\cite{zenger-sparse,bungartz}.
On the unit box, we form tensor products of hierarchical hats.
At level \(n\), the number of degrees of freedom decreases
from \(N_{\mathrm{full}}=(2^n-1)^d\) on the full grid to
\(N_{\mathrm{SG}}=O(2^n n^{d-1})\) on the sparse grid.
If all mixed partial derivatives up to order two in each variable
are bounded, the \(L^2\) interpolation error on the sparse grid is
of order \(2^{-2n}n^{d-1}\)~\cite[Theorem~3.8]{bungartz}.
Sparse tensor products have also been used in discontinuous
Galerkin methods~\cite{wang-sparse-dg} and mixed
methods~\cite{gradinaru-hiptmair}.
In our previous work, we used sparse tensor products to construct
higher-order de Rham complexes~\cite{hu-li-feec} and
Bernstein--Gelfand--Gelfand sequences~\cite{hu-li-bgg}.

For the fractional problem considered in this paper, the advantage
of choosing different grid levels in different coordinate directions
is particularly evident near the boundary.
On a smooth domain, the solution of the fractional Poisson problem
with zero exterior data can be written as \(u=\delta^s v\), where
\(\delta\) denotes the distance to the boundary and \(v\) is
H\"older continuous~\cite{rosoton}.
The factor \(\delta^s\) changes rapidly in the normal direction
but remains constant on each level set of \(\delta\).
On polygonal domains, weighted regularity estimates away from
the vertices also distinguish between normal and tangential
derivatives~\cite{faustmann-polygon}.
This difference makes anisotropic approximation a natural
choice~\cite{nitsche-singular}.
For example, near the horizontal edges of the square, the
sparse-grid space combines fine scales in the \(y\)-direction
with coarse scales in the \(x\)-direction.
The roles of \(x\) and \(y\) are reversed near the vertical edges.

A straightforward way to compute the sparse-grid matrix-vector
product is to express the sparse-grid stiffness matrix in terms
of the corresponding full-grid matrix.
Let \(P\) map the coefficients on the sparse grid to the nodal
values on the finest full grid.
Since the sparse-grid space is a subspace of the full-grid space,
the Galerkin matrices associated with the same
bilinear form satisfy
\[
 A_{\mathrm{SG}}=P^{\mathsf T}A_{\mathrm{full}}P .
\]
Using this relation, we can apply the full-grid FFT.
However, we still need to process vectors of length \(N_{\mathrm{full}}\)
at each iteration and thus cannot take full advantage of the
reduction in degrees of freedom on the sparse grid.
A more important question is whether we can perform the
matrix-vector multiplication in \(O(N_{\mathrm{SG}})\) operations.

On the unit box, our matrix-free prewavelet method achieves
this complexity by combining geometric screening and
translation invariance.
We replace the hierarchical hat basis of the sparse-grid space
with a basis of compactly supported prewavelets~\cite{hartmann-pflaum}.
The two vanishing moments of interior prewavelets motivate
a geometric criterion for selecting pairs of basis functions
before quadrature~\cite{bcr1991,harbrecht-multerer}.
We prove that at most \(C N_{\mathrm{SG}}\) pairs satisfy this criterion,
where \(C\) depends only on the dimension and the screening
parameters (Theorem~\ref{thm:screening-complexity}).
If we translate both basis functions by the same vector,
the corresponding stiffness entry remains unchanged.
Thus, all pairs in the same translation class can share a single
stencil coefficient.
Storing the stencils requires \(O(N_{\mathrm{SG}})\) space, and each
matrix-vector product takes \(O(N_{\mathrm{SG}})\) operations.

The tensor-product structure also simplifies the computation
of the stiffness entries. On unstructured simplicial meshes,
discretizing the energy form directly involves singular
integrals over pairs of elements~\cite{acosta}.
For elements that are far apart, we can reduce the cost by
interpolating the kernel~\cite{ainsworth}. When two elements meet, the
singularity of \(|x-y|^{-d-2s}\) requires special quadrature~\cite{acosta-duffy,feist-duffy}. This
limits how often we can reuse the value of an integral.

One way to avoid singular quadrature over pairs of elements is to use
a resolvent representation. For the spectral fractional Laplacian on
a bounded domain \(\Omega\), rational approximations~\cite{harizanov,li-li-reim}
lead to a family of shifted elliptic problems on \(\Omega\)~\cite{bonito,li-reduced-cg}.
For the integral fractional Laplacian considered in this paper, however,
the corresponding resolvent problems are posed on the whole space.
Bonito, Lei and Pasciak~\cite{bonito-integral} use finite elements on enlarged
domains to approximate the solutions of these problems.
Their method avoids singular quadrature, but each application
of the discrete fractional operator requires one auxiliary
elliptic solve per sinc quadrature node.

We instead use the heat semigroup on the whole space.
On Cartesian grids, the tensor-product structure of the heat
kernel allows us to avoid both domain truncation and auxiliary
elliptic solves.
We use the following Fourier representation~\cite{stinga}
\[
 |\xi|^{2s}=\frac{s}{\Gamma(1-s)}
 \int_0^\infty\left(1-\prod_{k=1}^d e^{-t\xi_k^2}\right)\frac{dt}{t^{1+s}} .
\]
For each fixed \(t\), the heat kernel is a product of
one-dimensional Gaussians.
Thus, at each time quadrature node, the heat kernel integral
can be evaluated as a product of one-dimensional integrals.
We use the same time quadrature weights on both grids.
On the full grid, we sum the contributions from all time
quadrature nodes for each displacement to form a single FFT
stencil.
On the sparse grid, we first compute the integrals on the
finest mesh and then use the refinement relation for hat
functions to obtain the integrals for each required pair
of levels.

The cost of solving the linear system also depends on the
number of iterations, which is affected by the choice of basis.
When nodal hat functions are used, the condition number of
the stiffness matrix grows like \(h^{-2s}\) as the mesh is
refined~\cite{ainsworth,ainsworth-mclean-tran-1999}.
Several preconditioners have been developed for fractional
Laplacians~\cite{bpx} and related integral
operators~\cite{tran-stephan-zaprianov,gimperlein-stocek-urzua}.
On an interval, if the spline wavelets are normalized in the
energy norm, the condition number of the stiffness matrix is
bounded independently of the mesh size.
The FFT can still be applied in nodal
coordinates~\cite{zhang-deng-karniadakis}.
On full grids in several dimensions, we apply the FFT in nodal
coordinates and use the diagonal entries of the stiffness
matrix in the prewavelet basis for preconditioning
(Section~\ref{sec:full-fft}).

On sparse grids, prewavelets serve two purposes. First, prewavelet basis improves the conditioning of the diagonally scaled stiffness matrix. Second, the two vanishing moments of interior prewavelets induce rapid decay of far-field interactions. Sparse grids have been used to discretize boundary integral equations [32] and to compress integral operators in wavelet bases [33]. For certain classes of integro-differential operators, the compression schemes in [34,35] preserve the convergence rate of the underlying sparse tensor discretization. For the integral fractional Laplacian, the hypersingularity of the kernel poses an additional computational challenge in evaluating the stiffness entries. We overcome this difficulty using Stinga’s heat semigroup formula and the tensor-product structure of the heat kernel.

Our geometric test treats each coordinate separately.
If the two factors are at the same level and at least one
is an interior prewavelet, we measure the distance between
their supports.
If the levels differ and the finer factor is an interior
prewavelet, we measure the distance from its support to the
nearest knot of the coarser factor. Apart from the coarse levels we protect, we discard a
pair if the distance exceeds the prescribed limit in any direction.
For a fixed coarse factor, the number of prewavelets that
pass the test at any finer level is bounded independently
of the level difference. Once we fix the levels and mask types of the two
prewavelets in each coordinate, their relative displacement determines
both the screening decision and the normalized stiffness entry
(Lemma~\ref{lem:translation}). We store a coefficient only if its
magnitude exceeds the prescribed threshold. Reusing this coefficient
for all translated pairs introduces no further approximation.

We use prewavelets on both sparse and full grids and compare
the computational costs of the two methods for a given accuracy.
In our fine-grid experiments, the two solvers achieved
comparable relative \(L^2\) accuracy, but the sparse-grid solver
used fewer degrees of freedom.
The total time for setup and one solve was also shorter on
the sparse grid.

In Section~\ref{sec:model}, we formulate the Galerkin problem and
construct the trial spaces on full and sparse grids.
Section~\ref{sec:quadrature} derives a common time quadrature rule
from the heat semigroup formula and gives an energy error estimate.
Section~\ref{sec:fast} presents the matrix-free algorithms and proves
a linear bound on the number of candidate pairs on the unit box.
In Section~\ref{sec:experiments}, we compare the accuracy, storage
requirements and computational cost of the two solvers on the square.
Section~\ref{sec:experiments-2} extends the comparison to the L-shaped
domain and the cube and presents a separate experiment on a polar
sparse grid for the five-dimensional ball.
We give implementation details and independent checks of the discrete
operators in~\ref{app:implementation}.

\section{Galerkin discretization and sparse trial spaces}\label{sec:model}
\subsection{Energy form and finite element equations}
Let \(\Omega\subset\mathbb R^d\) be a bounded Lipschitz domain
and take \(0<s<1\). Given \(f\in L^2(\Omega)\), we consider the
Dirichlet problem for the integral fractional Laplacian
\begin{equation}\label{eq:pde}
(-\Delta)^s u=f\quad\text{in }\Omega,\qquad
u=0\quad\text{in }\mathbb R^d\setminus\Omega .
\end{equation}

To incorporate the zero exterior condition, we introduce the
energy space
\[
\widetilde H^s(\Omega)
=\{v\in H^s(\mathbb R^d):v=0\ \text{a.e. in }\mathbb R^d\setminus\Omega\}.
\]
For \(u,v\in\widetilde H^s(\Omega)\), we define the symmetric
bilinear form
\begin{equation}\label{eq:energy}
a(u,v)=\frac{C_{d,s}}2\iint_{\mathbb R^d\times\mathbb R^d}
  \frac{(u(x)-u(y))(v(x)-v(y))}{|x-y|^{d+2s}}\,dx\,dy,
\end{equation}
where \(C_{d,s}=4^ss\Gamma(d/2+s)/(\pi^{d/2}\Gamma(1-s))\).
If \(a(v,v)=0\), then \(v\) is constant almost everywhere in
\(\mathbb R^d\). Since \(v\) vanishes outside \(\Omega\), this constant
must be zero. Thus \(a(\cdot,\cdot)\) is positive definite and
induces the energy norm \(\norm{v}_a^2=a(v,v)\).

In the variational formulation of \eqref{eq:pde}
(see, e.g.,~\cite{acosta}), we seek
\(u\in\widetilde H^s(\Omega)\) such that
\[
a(u,v)=(f,v)_{L^2(\Omega)}
\qquad\forall\,v\in\widetilde H^s(\Omega).
\]

Let \(V_h\subset\widetilde H^s(\Omega)\) be a finite element
space with basis \(\{\phi_i\}_{i=1}^N\).
The finite element approximation \(u_h\in V_h\) is defined by
\[
a(u_h,v_h)=(f,v_h)_{L^2(\Omega)}
\qquad\forall\,v_h\in V_h.
\]

Writing \(u_h=\sum_{j=1}^N u_j\phi_j\) and taking
\(v_h=\phi_i\), \(i=1,\ldots,N\), we obtain the linear system
\begin{equation}\label{eq:galerkin}
A\bm u=\bm b,\qquad A_{ij}=a(\phi_j,\phi_i),\qquad
b_i=\int_\Omega f(x)\phi_i(x)\,dx ,
\end{equation}
where \(\bm u=(u_i)_{i=1}^N\).
The resulting stiffness matrix \(A\) is symmetric and positive definite.
Galerkin orthogonality gives
\begin{equation}\label{eq:galerkin-orthogonality}
\norm{u-u_h}_a=\inf_{v_h\in V_h}\norm{u-v_h}_a .
\end{equation}
\subsection{Full and sparse tensor products}
For each integer \(\ell\ge1\), let \(V_\ell\) be the space of
continuous piecewise linear functions on the dyadic mesh of \((0,1)\)
with mesh size \(2^{-\ell}\). The functions in this space vanish
at both endpoints. We write \(V_0=\{0\}\) and \(r_+=\max\{r,0\}\). The hats at the new nodes span the hierarchical complement \(W_\ell\),
\[
\varphi_{\ell,i}(x)=(1-|2^\ell x-i|)_+,\qquad i=1,3,\dots,2^\ell-1,\qquad
V_\ell=V_{\ell-1}\oplus W_\ell.
\]
On the unit box we use \(Q_1\) elements of degree at most one per variable on each cell. At level \(n\ge1\) put \(|\bm\ell|_1=\sum_{j=1}^d\ell_j\). The sparse index set and the two \(Q_1\) spaces are
\begin{equation}\label{eq:trial-spaces}
 \mathcal I_{n,d}=\{\bm\ell\in\mathbb Z_{\ge1}^d:|\bm\ell|_1\le n+d-1\},\quad
 V_n^{\mathrm{full}}=\bigoplus_{1\le\ell_1,\ldots,\ell_d\le n}\bigotimes_{j=1}^d W_{\ell_j},\quad
 V_n^{\mathrm{SG}}=\bigoplus_{\bm\ell\in\mathcal I_{n,d}}\bigotimes_{j=1}^d W_{\ell_j}.
\end{equation}
The sparse index set is downward closed. If \(\bm\ell\in\mathcal I_{n,d}\) and \(\bm1\le\bm k\le\bm\ell\) componentwise for an integer vector \(\bm k\), then \(\bm k\in\mathcal I_{n,d}\). Write \(N_{\mathrm{full}}=\dim V_n^{\mathrm{full}}\) and \(N_{\mathrm{SG}}=\dim V_n^{\mathrm{SG}}\). On the square let \(\mathcal I_n=\mathcal I_{n,2}\). Counting the \(2^{\ell-1}\) hats in each \(W_\ell\) gives
\begin{equation}\label{eq:nsg}
N_{\mathrm{full}}=(2^n-1)^2,\qquad
N_{\mathrm{SG}}=\sum_{k=2}^{n+1}(k-1)2^{k-2}=1+(n-1)2^n .
\end{equation}
At level \(n\) we have \(V_n^{\mathrm{SG}}\subset V_n^{\mathrm{full}}\). By \eqref{eq:galerkin-orthogonality} the full-grid energy error is therefore no larger than the sparse-grid error. At a prescribed accuracy the two levels may differ.

\subsection{Compact prewavelets for the sparse trial space}\label{sec:pw-basis}
Both hierarchical hats and compactly supported prewavelets span
the sparse-grid space \(V_n^{\mathrm{SG}}\). For each odd interior index \(i\) at
level \(\ell\ge2\), we construct \(q_{\ell,i}\) from neighboring nodal
hats \(\varphi_{\ell,j}\) centered at \(j2^{-\ell}\)~\cite{goubet-1993}.
We use the following prewavelet masks~\cite[Fig.~4.11]{bungartz}
\begin{equation}\label{eq:prewavelet-mask}
 \begin{aligned}
 q_{\ell,i}
 &=\tfrac{1}{10}(\varphi_{\ell,i-2}-6\varphi_{\ell,i-1}
        +10\varphi_{\ell,i}-6\varphi_{\ell,i+1}+\varphi_{\ell,i+2}),
 &&3\le i\le2^\ell-3,\\
 q_{\ell,1}
 &=\tfrac{1}{10}(9\varphi_{\ell,1}-6\varphi_{\ell,2}+\varphi_{\ell,3}).
 \end{aligned}
\end{equation}
The first line defines the interior
prewavelets~\cite[cf.][Sec.~4]{vonpetersdorff-schwab-1996}.
The indices of the left and right boundary prewavelets
are \(i=1\) and \(i=2^\ell-1\), respectively. The right mask is the reflection of the left mask in the second line. At the coarsest one-dimensional level \(\ell=1\), the only interior node is \(x=1/2\). Its hat \(q_{1,1}=\varphi_{1,1}\) spans \(V_1\) and is called the scaling function. The hat coefficients distinguish four mask types, one each for the scaling function and the left boundary, interior and right boundary prewavelets. We treat the scaling function as a boundary-type factor only in the geometric screening step.

\begin{figure}[htbp]\centering
\begin{tikzpicture}
\begin{axis}[width=0.80\textwidth,height=4.6cm,xmin=0,xmax=1,ymin=-0.8,ymax=1.2,
 xtick={0,0.25,0.5,0.75,1},xticklabels={$0$,$\frac14$,$\frac12$,$\frac34$,$1$},
 minor xtick={0.125,0.375,0.625,0.875},xminorgrids,xmajorgrids,
 minor grid style={gray!23},major grid style={gray!23},
 ytick={-0.6,0,0.5,1},yticklabels={$-0.6$,$0$,$0.5$,$1$},
 axis lines*=left,tick label style={font=\small},insetlegend,legend pos=north east]
\addplot[gray,densely dotted,thick] coordinates {(0.5,0) (0.625,1) (0.75,0)};
\addlegendentry{Hat \(\varphi_{3,5}\)}
\addplot[black,thick,mark=*,mark size=1.2pt] coordinates {(0.25,0) (0.375,0.1) (0.5,-0.6) (0.625,1) (0.75,-0.6) (0.875,0.1) (1,0)};
\addlegendentry{Interior \(q_{3,5}\)}
\addplot[teal!75!black,thick,dashed,mark=square*,mark size=1.2pt] coordinates {(0,0) (0.125,0.9) (0.25,-0.6) (0.375,0.1) (0.5,0)};
\addlegendentry{Boundary \(q_{3,1}\)}
\addplot[black,thin,forget plot] coordinates {(0,0) (1,0)};
\end{axis}
\end{tikzpicture}
\caption{A nodal hat, an interior prewavelet, and a boundary prewavelet at level three. Markers give the nodal values. The interior prewavelet \(q_{3,5}\) uses the first mask in \eqref{eq:prewavelet-mask} even though its support reaches \(x=1\).}
\label{fig:prewavelets}
\end{figure}
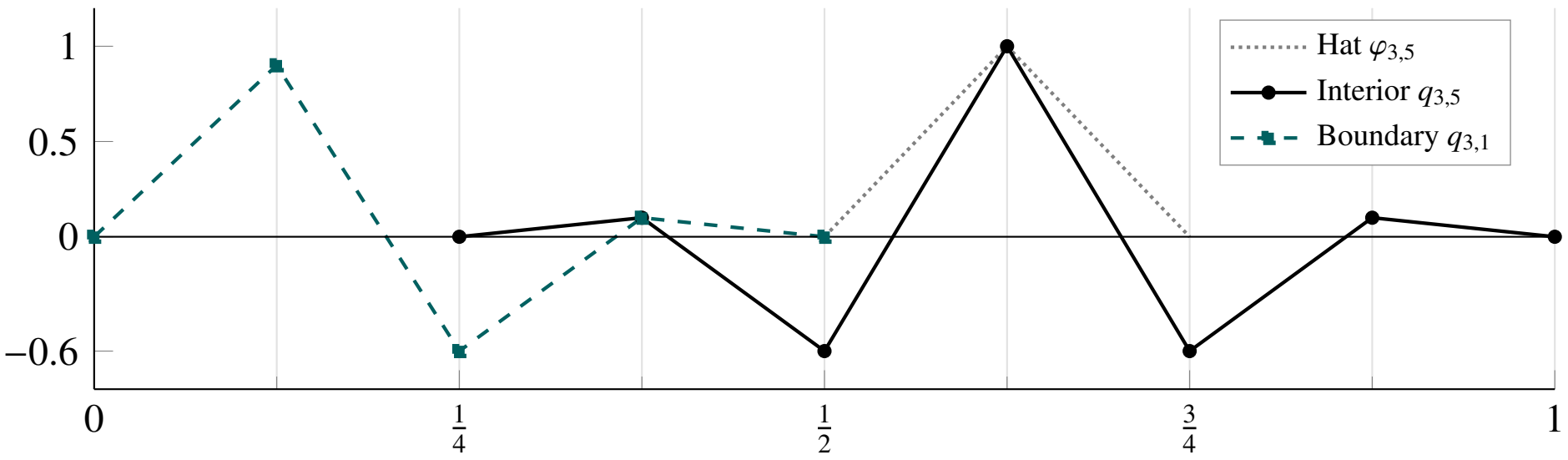

Set \(Z_1=V_1=\operatorname{span}\{q_{1,1}\}\). For \(\ell\ge2\), a zero-extended interior prewavelet has zero mean and zero first moment. A boundary prewavelet has integral \(2^{1-\ell}/5\). Both types are \(L^2\)-orthogonal to \(V_{\ell-1}\), and the odd-indexed prewavelets span \(Z_\ell=V_\ell\ominus_{L^2}V_{\ell-1}\). Figure~\ref{fig:prewavelets} illustrates the two types.

\begin{lemma}[Equality of trial spaces]\label{lem:pw-space}
The tensor-product prewavelets with level vectors in \(\mathcal I_{n,d}\) from \eqref{eq:trial-spaces} form a basis for the sparse grid space,
\[
 \bigoplus_{\bm\ell\in\mathcal I_{n,d}}\bigotimes_{j=1}^d Z_{\ell_j}
 =\sum_{\bm\ell\in\mathcal I_{n,d}}\bigotimes_{j=1}^d V_{\ell_j}
 = V_{n,d}^{\mathrm{SG}} .
\]
\end{lemma}
\begin{proof}
Expand each \(V_{\ell_j}=Z_1\oplus\cdots\oplus Z_{\ell_j}\). Since \(\mathcal I_{n,d}\) is downward closed, it contains every resulting multi-index. Conversely, \(Z_{\ell_j}\subset V_{\ell_j}\). The same expansion with the hierarchical-hat complements gives the usual sparse grid.
\end{proof}

\subsection{A conforming patch space on the L-shaped domain}\label{sec:ldomain}\label{sec:ldomain-spaces}
\begin{figure}[htbp]\centering
\begin{tikzpicture}[scale=3.1]
\fill[blue!8] (0,0) rectangle (1,.5);
\fill[teal!16] (0,.5) rectangle (.5,1);
\draw[thick] (0,0)--(1,0)--(1,.5)--(.5,.5)--(.5,1)--(0,1)--cycle;
\draw[thick,dashed,blue!65!black] (0,.5)--(.5,.5);
\node at (.50,.23) {$D$};\node at (.25,.76) {$S$};
\node[above] at (.25,.50) {$I$};\node at (.76,.76) {$u=0$};
\end{tikzpicture}
\caption{Patch interiors and common trace on \(\Omega_L\). The missing quarter belongs to the exterior.}\label{fig:ldomain-patches}
\end{figure}
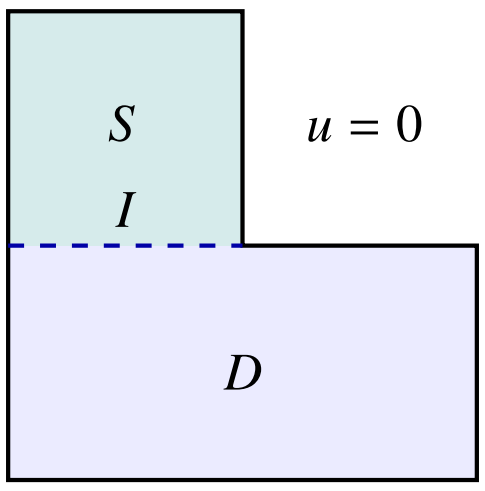

We divide the L-shaped domain \(\Omega_L=(0,1)^2\setminus[1/2,1)^2\)
into a square \(S\) and a rectangle \(D\). Their common interface is
\(I=(0,1/2)\times\{1/2\}\) (Figure~\ref{fig:ldomain-patches}).
At level \(n\), let \(p=2^n\). The \(p\times p\) grid on \(S\) and
the \(2p\times p\) grid on \(D\) both have mesh width \(1/(2p)\).
Since \(D\) is twice as wide as \(S\), we allow one more horizontal
level on \(D\). We rescale each patch to the unit square. For positive
integers \(\ell_x,\ell_y\), the index sets for the interior basis functions are
\[
\mathcal I_S(n)=\{(\ell_x,\ell_y): \ell_x+\ell_y-1\le n\},\qquad
\mathcal I_D(n)=\{(\ell_x,\ell_y): \max(1,\ell_x-1)+\ell_y-1\le n\}.
\]
Interior basis functions vanish on the boundary of their own patch.
We extend each hierarchical hat \(g\) of level at most \(n\)
on \((0,1/2)\) by zero to the right.
In physical coordinates, its tensor product with the hat
centered at \(y=1/2\) gives the interface basis function
\(\phi_I(x,y)=g(x)(1-2|y-1/2|)\).
Since the second factor equals one on \(I\), both traces equal
\(g\) and \(\phi_I\) is continuous across the interface.
Let \(d_n=1+(n-1)p\). The interior spaces have dimensions \(d_n\) on
\(S\) and \(2d_n+p-1\) on \(D\). The interface contributes another
\(p-1\) degrees of freedom, so
\[
 N_{\mathrm{SG},L}=1+(3n-1)2^n,\qquad
 N_{\mathrm{full},L}=3\cdot 4^n-4\cdot 2^n+1 .
\]

To see how the two interiors interact, take an interior hat
\(\phi_i\) on \(S\) and another hat \(\phi_j\) in the interior of \(D\).
Since \(\phi_i\phi_j=0\) almost everywhere, only the two cross terms in
\eqref{eq:energy} remain, giving
\[
 a(\phi_j,\phi_i)=-C_{2,s}\iint\phi_i(x)\phi_j(y)|x-y|^{-2-2s}\,dy\,dx<0 .
\]
The interior degrees of freedom of the two patches therefore couple
both directly and through the interface.
\section{Heat representation and time quadrature}\label{sec:quadrature}
We use the heat kernel on the whole space to represent the energy
form and derive a common time quadrature rule for the two grids.
\subsection{Separation of the Galerkin entries}\label{sec:heat}
For \(\lambda\ge0\) and \(0<s<1\), we have the scalar semigroup
identity~\cite{stinga}
\[
\lambda^s=c_s\int_0^\infty(1-e^{-t\lambda})\,\frac{dt}{t^{1+s}},
\qquad c_s=\frac{s}{\Gamma(1-s)} .
\]
In the Fourier representation of the energy form~\cite{kwasnicki-equivalent},
we set \(\lambda=|\xi|^2\). Multiplication by \(e^{-t|\xi|^2}\) in
Fourier space amounts to convolving the zero extension of \(\phi_j\)
with \(G_t\). We then take the \(L^2(\mathbb R^d)\) inner product with
\(\phi_i\) to obtain
\begin{align}
A&=c_s\int_0^\infty [M-H(t)]\,\frac{dt}{t^{1+s}},\qquad M_{ij}=(\phi_j,\phi_i)_{L^2(\Omega)},\label{eq:heat}\\
H(t)_{ij}&=\iint_{\mathbb R^d\times\mathbb R^d}\phi_i(x)G_t(x-y)\phi_j(y)\,dy\,dx,\qquad
G_t(z)=(4\pi t)^{-d/2}e^{-|z|^2/(4t)} .\label{eq:heat-kernel}
\end{align}
In two dimensions, let \(\phi^x_{i_x},\phi^y_{i_y}\) denote the zero
extensions of the two factors of a tensor-product basis function.
On the full grid, we order the basis functions so that the \(x\)-index
varies fastest. Then
\begin{gather}
 \phi_{(i_x,i_y)}(x,y)=\phi^x_{i_x}(x)\,\phi^y_{i_y}(y),\qquad
 g_t(r)=(4\pi t)^{-1/2}e^{-r^2/(4t)},\notag\\
 (M_\alpha)_{ij}=\int_{\mathbb R}\phi_i^\alpha(\xi)\,\phi_j^\alpha(\xi)\,d\xi,\qquad
 (H_\alpha(t))_{ij}=\iint_{\mathbb R^2}\phi_i^\alpha(\xi)\,g_t(\xi-\eta)\,
                          \phi_j^\alpha(\eta)\,d\eta\,d\xi,\notag\\
 M=M_y\otimes M_x,\qquad H(t)=H_y(t)\otimes H_x(t).\label{eq:separation}
\end{gather}
In any dimension, \(G_t(z)=\prod_{k=1}^d g_t(z_k)\). Each entry of
\(H(t)\) is therefore a product of one-dimensional heat kernel pairings
evaluated at the same time \(t\). On the sparse grid we compute only
the entries we need.
\subsection{Analytic tails and quadrature in logarithmic time}\label{sec:small-time}\label{sec:fixed-quadrature}
As \(t\to0\), \(H(t)\) approaches \(M\), and direct subtraction can
cause cancellation. For large \(t\), the bounded supports of the basis
functions allow a uniform expansion of the Gaussian kernel. We split
the integral in \eqref{eq:heat} at \(0<T_0<T_1\). We integrate the
leading terms analytically on the two outer intervals and use quadrature
in \(z=\log t\) on the middle interval. We denote the three integrals
by \(A_{\mathrm{small}}, A_{\mathrm{mid}}, A_{\mathrm{large}}\),
respectively.

\paragraph{Small times}
Set \(D_\alpha(t)=M_\alpha-H_\alpha(t)\) for \(\alpha\in\{x,y\}\). Insert \(H_\alpha=M_\alpha-D_\alpha\) in \eqref{eq:separation} to get
\[
\begin{aligned}
 M-H(t)
 &=M_y\otimes D_x(t)+D_y(t)\otimes H_x(t)\\
 &=M_y\otimes D_x(t)+D_y(t)\otimes M_x-D_y(t)\otimes D_x(t).
\end{aligned}
\]
To expand \(D_y(t)\otimes D_x(t)\) near zero, use the following lemma.

\begin{lemma}[Small-time expansion]\label{lem:small-time}
Let \(\Xi_x\) be the set of all knots of the zero-extended
hat functions \(\phi_i^x\), including the endpoints of their
supports. Let \(h_*\) be the minimum distance between
distinct knots. For \(\xi\in\Xi_x\), let \(d_i(\xi)\) be
the right slope of \(\phi_i^x\) at \(\xi\) minus its
left slope. Define
\[
  (K_x)_{ij}=\bigl((\phi_j^x)',(\phi_i^x)'\bigr)_{L^2(\mathbb R)},
  \qquad
  (J_x)_{ij}=\sum_{\xi\in\Xi_x}d_i(\xi)d_j(\xi).
\]
On this fixed grid, the following expansion holds in the
matrix spectral norm
\[
  H_x(t)=M_x-tK_x+\eta t^{3/2}J_x+\mathcal R_x(t),\qquad
  \eta=\frac{2}{3\sqrt\pi},\qquad
  \norm{\mathcal R_x(t)}_2\le C t^{3/2}e^{-h_*^2/(4t)} .
\]
Here the constant \(C\) may depend on the choice of basis
functions but is independent of \(t\).
\end{lemma}

\begin{proof}
The second derivative of the hat function \(\phi_i^x\)
in the sense of distributions is
\(\sum_\xi d_i(\xi)\delta_\xi\).
Differentiating the heat kernel pairing twice with respect
to time, we obtain
\[
  H_{x,ij}''(t)=\sum_{\xi,\zeta}d_i(\xi)d_j(\zeta)g_t(\xi-\zeta),
  \qquad
  H_x(0)=M_x,\quad H_x'(0)=-K_x .
\]
Integrating twice with respect to time, we obtain
\[
  H_x(t)=M_x-tK_x+\int_0^t(t-u)H_x''(u)\,du .
\]
In the above double sum, the contribution of the terms
with \(\xi=\zeta\) is \(J_x\) times the following integral
\[
  \int_0^t(t-u)(4\pi u)^{-1/2}\,du=\eta t^{3/2}.
\]
For distinct knots \(\xi\) and \(\zeta\) and \(0<u\le t\),
the Gaussian kernel contains an additional factor
\[
  e^{-(\xi-\zeta)^2/(4u)}\le e^{-h_*^2/(4t)}.
\]
This gives the estimate for the remainder stated in the
lemma.
\end{proof}

We define \(K_y,J_y,\mathcal R_y\) in the same way.
Let \(T_0=h_*^2/128\), where \(h_*\) is the smallest physical mesh
width covered by the quadrature rule. For \(0<t\le T_0\), the
exponential factor in Lemma~\ref{lem:small-time} is at most \(e^{-32}\).
We therefore omit the remainder and replace \(D_\alpha(t)\) by
\(D_\alpha^0(t)=tK_\alpha-\eta t^{3/2}J_\alpha\). This gives
\[
  \widetilde A_{\mathrm{small}}=c_s\int_0^{T_0}
  \bigl[M_y\otimes D_x^0(t)+D_y^0(t)\otimes M_x
  -D_y^0(t)\otimes D_x^0(t)\bigr]\,
  \frac{dt}{t^{1+s}} .
\]
The weight corresponding to \(t^p\) is
\[
  \beta_p=c_s\int_0^{T_0}t^{p-1-s}\,dt
         =c_s\,\frac{T_0^{p-s}}{p-s},\qquad p>s .
\]
In two dimensions, expanding the products gives
\[
\begin{aligned}
  \widetilde A_{\mathrm{small}}
  &= \beta_1(M_y\otimes K_x+K_y\otimes M_x)
    -\eta\beta_{3/2}(M_y\otimes J_x+J_y\otimes M_x)\\
  &\quad-\beta_2 K_y\otimes K_x
    +\eta\beta_{5/2}(K_y\otimes J_x+J_y\otimes K_x)
    -\eta^2\beta_3 J_y\otimes J_x .
\end{aligned}
\]
In \(d\) dimensions we subtract the tensor product of the matrices
\(M_\alpha-tK_\alpha+\eta t^{3/2}J_\alpha\) from \(M\).
The term containing only mass matrices cancels. Among the remaining
\(3^d-1\) terms, each product containing \(k\) stiffness matrices and \(j\)
slope-jump matrices has weight
\(-(-1)^k\eta^j\beta_{k+3j/2}\).
For hierarchical hats, we have \(M_x=P^{\mathsf T}M_hP\) and
\(K_x=P^{\mathsf T}K_hP\). Here \(M_h,K_h\) are the nodal mass and
stiffness matrices on the finest grid, respectively, and
\(P_{ia}=\phi_a^x(x_i)\) at the interior nodes.

\paragraph{Large times}
For \(t\ge T_1\), we replace \(e^{-|x-y|^2/(4t)}\) by one in
\eqref{eq:heat-kernel} to obtain \(H_0(t)=(4\pi t)^{-d/2}\bm\nu\bm\nu^{\mathsf T}\),
where \(\nu_i=\int_\Omega\phi_i(x)\,dx\). Integrating in time gives
\[
 \widetilde A_{\mathrm{large}}
 =c_s\left[\frac{T_1^{-s}}{s}M-
 \frac{T_1^{-s-d/2}}{(4\pi)^{d/2}(s+d/2)}\bm\nu\bm\nu^{\mathsf T}\right].
\]
On the unit box, we use \(0\le1-e^{-v}\le v\) with \(v=|x-y|^2/(4t)\)
to obtain the pointwise estimate
\[
 (4\pi t)^{-d/2}\bigl|e^{-|x-y|^2/(4t)}-1\bigr|
 \le \frac{d}{4(4\pi)^{d/2}}\,t^{-d/2-1}.
\]
Since the box has unit volume, the integral operator with this kernel
remainder satisfies the same bound in the \(L^2\) operator norm.
Let \(E_{\mathrm{large}}\) denote the error in the large-time approximation
of the operator. Its Galerkin
matrix is \(A_{\mathrm{large}}-\widetilde A_{\mathrm{large}}\).
Integrating in time gives
\[
 \|E_{\mathrm{large}}\|_{L^2(\Omega)\to L^2(\Omega)}
 \le \frac{c_s d}{4(4\pi)^{d/2}}\int_{T_1}^\infty t^{-2-s-d/2}\,dt
 =\frac{c_s d}{4(4\pi)^{d/2}\gamma}\,T_1^{-\gamma},
 \qquad \gamma=1+s+d/2 .
\]
In the experiments on Cartesian grids, we set \(\varepsilon_{\mathrm{tail}}=10^{-8}\)
and choose the smallest \(T_1\ge4\) for which the above bound
does not exceed \(\varepsilon_{\mathrm{tail}}/20\).

\paragraph{Quadrature on the middle interval}
With the change of variables \(z=\log t\), we obtain
\[
 A_{\mathrm{mid}}
 =c_s\int_{T_0}^{T_1}[M-H(t)]\,\frac{dt}{t^{1+s}}
 =c_s\int_{\log T_0}^{\log T_1}[M-H(e^z)]\,e^{-sz}\,dz .
\]
Equal steps in \(z\) give geometrically spaced points in \(t\).
The shortest subintervals lie near \(T_0\). For a maximum step size
\(\Delta_{\max}\) in \(z\), we set
\[
 n_{\mathrm p}=\left\lceil\frac{\log(T_1/T_0)}{\Delta_{\max}}\right\rceil,\qquad
 h_z=\frac{\log(T_1/T_0)}{n_{\mathrm p}},\qquad
 a_p=\log T_0+p h_z\quad (p=0,\ldots,n_{\mathrm p}).
\]
We map the \(n_{\mathrm G}\)-point Gauss--Legendre rule
\((\xi_j,\omega_j)\) from \([-1,1]\) to \([a_{p-1},a_p]\) to obtain
\begin{equation}\label{eq:fixed-panel-heat}
 z_{pj}=\frac{a_{p-1}+a_p}{2}+\frac{h_z}{2}\xi_j,\qquad
 t_{pj}=e^{z_{pj}},\qquad
 w_{pj}=c_s\,\frac{h_z}{2}\,\omega_j e^{-sz_{pj}} .
\end{equation}
In the main experiments on Cartesian grids, we take \(\Delta_{\max}=3\)
and \(n_{\mathrm G}=8\). All matrix entries share the same
\(R=n_{\mathrm p} n_{\mathrm G}\) quadrature nodes and weights. With
\(q=(p-1)n_{\mathrm G}+j\), we write \((t_q,w_q)=(t_{pj},w_{pj})\).

At each time node, the width of the Gaussian kernel determines which
rule we use for the spatial integrals in \eqref{eq:separation}.
For narrow kernels, we compute \(D_\alpha\) directly from the remainders
in the analytic antiderivatives to avoid cancellation. We use 24-point Gaussian quadrature for kernels of
intermediate width and a moment expansion for wide kernels.
With these spatial approximations \(\widetilde H(t_q)\), we obtain
the quadrature matrix
\begin{equation}\label{eq:discrete-heat}
 \begin{aligned}
 \widetilde A_{\mathrm{mid}}&:=\sum_{q=1}^{R}w_q[M-\widetilde H(t_q)],\qquad w_q>0,\\
 \widetilde A&=\widetilde A_{\mathrm{small}}+\widetilde A_{\mathrm{mid}}+\widetilde A_{\mathrm{large}} .
 \end{aligned}
\end{equation}
If we evaluate the heat pairings exactly, each matrix \(M-H(t_q)\)
is positive semidefinite because the corresponding Fourier
multiplier satisfies \(1-e^{-t_q|\xi|^2}\ge0\). Since all the weights
in \eqref{eq:fixed-panel-heat} are positive, the weighted sum
is also positive semidefinite.

\subsection{An energy estimate for the computed solution}\label{sec:iteration-error}
The following proposition bounds the error in the energy norm.

\begin{proposition}\label{prop:error-split}
Let \(\widehat u_h=\sum_i\widehat u_i\phi_i\) and denote its
coefficient vector by \(\widehat{\bm u}\). Let \(\widetilde{\bm b}\) denote the load vector used in the computation. The corresponding
residual is \(\bm r=\widetilde{\bm b}-\widetilde A\widehat{\bm u}\).
Assume that \(\widetilde A\) is symmetric and that the relative
perturbation satisfies
\begin{equation}\label{eq:relative-perturbation}
\delta_A=\norm{A^{-1/2}(\widetilde A-A)A^{-1/2}}_2<1.
\end{equation}
Then \(\widetilde A\) is positive definite, and
\[
\norm{u-\widehat u_h}_a\le\inf_{v_h\in V_h}\norm{u-v_h}_a+
\frac{\delta_A\norm{u_h}_a+\norm{\bm b-\widetilde{\bm b}}_{A^{-1}}+
      \norm{\bm r}_{A^{-1}}}{1-\delta_A},\qquad \norm{\bm v}_C^2=\bm v^TC\bm v .
\]
\end{proposition}
\begin{proof}
All eigenvalues of \(A^{-1/2}\widetilde A A^{-1/2}\) belong
to the interval \([1-\delta_A,1+\delta_A]\). We apply the resulting
bound on the norm of the inverse to the identity
\(\widetilde A(\bm u-\widehat{\bm u})=(\widetilde A-A)\bm u+\bm b-\widetilde{\bm b}+\bm r\).
The estimate then follows from \eqref{eq:galerkin-orthogonality}
and the triangle inequality.
\end{proof}
\section{Matrix-free multiplication on full and sparse grids}\label{sec:fast}
By translation invariance, we can apply the matrix in
\eqref{eq:discrete-heat} without assembling it. On a full grid, we group
nodal pairs by displacement. On a sparse grid, we group prewavelet pairs by
level, mask type and displacement in each direction.

\subsection{FFT multiplication on the uniform full grid}\label{sec:full-fft}

On a uniform square grid with \(m\) interior nodes per direction,
all nodal hats are translates of one zero-extended tensor-product hat.
A common translation of two hats leaves the entries in \eqref{eq:energy}
and \eqref{eq:discrete-heat} unchanged. Let \(a_{r,u}\) and
\(\widetilde a_{r,u}\) denote the exact entry and its quadrature
approximation at displacement \((r,u)\) in mesh units. Then
\begin{equation}\label{eq:toeplitz}
 A_{(i,j),(k,l)}=a_{i-k,j-l},\qquad
 (\widetilde A\bm v)_{ij}=\sum_{k,l=1}^{m}\widetilde a_{i-k,j-l}\,v_{kl}.
\end{equation}
Set \(h=1/(m+1)\) and \(\varphi_h(x)=(1-|x|/h)_+\). At offset \(r\), the
one-dimensional mass and heat entries are
\[
 \mu_r=\int_{\mathbb R}\varphi_h(x-rh)\varphi_h(x)\,dx,\qquad
 \theta_r(t)=\int_{-h}^{h}\!\int_{-h}^{h}
   \varphi_h(x)\,g_t(rh+x-y)\,\varphi_h(y)\,dy\,dx .
\]
Let \(\widetilde\theta_r(t_q)\) denote the numerical approximation to
\(\theta_r(t_q)\). From \eqref{eq:separation} and \eqref{eq:discrete-heat}
we obtain the stencil coefficient
\begin{equation}\label{eq:full-stencil-weight}
 \widetilde a_{r,u}
 =\widetilde a^{\mathrm{small}}_{r,u}
 +\sum_{q=1}^{R} w_q
   \bigl[\mu_r\mu_u-\widetilde\theta_r(t_q)\widetilde\theta_u(t_q)\bigr]
 +\widetilde a^{\mathrm{large}}_{r,u}.
\end{equation}
We evaluate both tail terms at the same displacement. Using the identity in
Section~\ref{sec:small-time}, we write the difference in brackets as
\[
 \mu_r\mu_u-\widetilde\theta_r(t_q)\widetilde\theta_u(t_q)
 =\underbrace{\bigl[\mu_r-\widetilde\theta_r(t_q)\bigr]}_{\delta_r(t_q)}\,\mu_u
 +\widetilde\theta_r(t_q)\,\underbrace{\bigl[\mu_u-\widetilde\theta_u(t_q)\bigr]}_{\delta_u(t_q)} .
\]
When \(\sqrt{t_q}\le h/4\), we avoid cancellation by computing
\(\delta_r,\delta_u\) directly from the antiderivative remainders. We then
recover \(\widetilde\theta_r=\mu_r-\delta_r\). Let \(\kappa_r,\sigma_r\)
denote the entries of \(K\) and \(J\), respectively, at offset \(r\). For
hats on a uniform grid, we have
\[
 \begin{array}{c|rrrr}
 |r|&0&1&2&\ge 3\\ \hline
 \mu_r/h       &2/3&1/6&0&0\\
 h\kappa_r     &2&-1&0&0\\
 h^2\sigma_r   &6&-4&1&0
 \end{array}
\]
For each tensor product in the tail formulas of Section~\ref{sec:small-time},
we multiply the one-dimensional entries at offsets \(r\) and \(u\).
On this grid, \(\nu_i=h^2\).

For the FFT convolution, we write \(\bm d=(r,u)\) and reindex the interior
nodes by \(I_m=\{0,\ldots,m-1\}^2\). Let \(\mathcal F_L\) denote the
two-dimensional FFT on an \(L\times L\) array, with
\(L=2^{\lceil\log_2(2m-1)\rceil}\).
\begin{enumerate}[leftmargin=*,nosep]

\item \emph{Precompute the stencil spectrum.} Compute the stencil coefficients \(\widetilde a_{\bm d}\) from \eqref{eq:full-stencil-weight} once. Embed the stencil in a zero-initialized array \(C\) by reducing each displacement component modulo \(L\), and store its spectrum \(\widehat C\).
\[
 C_{\bm d\bmod L}=\widetilde a_{\bm d}
 \quad\bigl(\bm d\in\{1-m,\ldots,m-1\}^2\bigr),\qquad
 \widehat C=\mathcal F_L C .
\]
\item \emph{Use the FFT for each matrix-vector product.}
Fill the upper left block with the entries of \(\bm v\),
one column at a time. Set all entries outside \(I_m\) to zero.
Denote entrywise multiplication by \(\odot\) and compute
\[
 V|_{I_m}=\operatorname{reshape}_{m\times m}(\bm v),\qquad
 Y=\mathcal F_L^{-1}\bigl(\widehat C\odot\mathcal F_L V\bigr).
\]
\item \emph{Extract the product.} Read the upper left \(m\times m\)
block column by column to obtain
\(\widetilde A\bm v=\operatorname{vec}(Y|_{I_m})\).
\end{enumerate}
Since \(L\ge2m-1\), the offsets in each direction remain distinct modulo
\(L\). The upper left block therefore gives the nonperiodic convolution in
\eqref{eq:toeplitz}. The argument extends to higher dimensions. On the
square, \(N=m^2\) and the costs of the nodal FFT are
\begin{equation}\label{eq:fullcost}
 \underbrace{O(RN+N\log N)}_{\text{setup}},\qquad
 \underbrace{O(N\log N)}_{\text{one product}},\qquad
 \underbrace{O(N)}_{\text{storage requirement}}.
\end{equation}
The matrix \(W\) with entries \(W_{aj}=\psi_j(\bm x_a)\) maps full-grid
prewavelet coefficients to nodal values. For the preconditioned conjugate
gradient (PCG) method, we use the diagonal of the stiffness matrix
in the prewavelet basis.
\[
 S_{\rm F}=W^{\mathsf T}\widetilde A W,\qquad
 S_{\rm F}\bm c=W^{\mathsf T}\bm b,\qquad
 D_{\rm F}=\operatorname{diag}(S_{\rm F}),\qquad \bm u=W\bm c .
\]
Each PCG step in nodal coordinates uses the FFT for the product and applies \(W D_{\rm F}^{-1}W^{\mathsf T}\) to the residual. Both \(W\) and its transpose act one coordinate at a time. Pairing a prewavelet with itself via the nodal stencil gives its diagonal entry. Our full-grid setup and storage costs include these transforms and the diagonal.
\subsection{Normalization and screening of the prewavelet stiffness matrix}\label{sec:apriori-wavelet}
We normalize the sparse-grid prewavelets before compressing the
stiffness matrix. Let \(N=N_{\mathrm{SG}}=\dim V_{n,d}^{\mathrm{SG}}\). In the
hierarchical hat basis \(\{\Phi_i\}_{i=1}^N\), numerical quadrature gives
the system \(\widetilde A\bm u=\bm b\). The columns of \(T\) are the
coefficient vectors of the tensor-product prewavelets
\(\{\psi_j\}_{j=1}^N\) in this basis. Testing with \(\Phi_i\) gives the
load component \(b_i\).
\[
  \psi_j=\sum_{i=1}^N T_{ij}\Phi_i,\qquad
  b_i=\int_\Omega f(x)\Phi_i(x)\,dx .
\]
Changing to the prewavelet basis gives the stiffness matrix \(S=T^{\mathsf T}\widetilde A T\). To use the same threshold at all levels, we multiply
each \(\psi_j\) by \(1/\sqrt{S_{jj}}\), assuming \(S_{jj}>0\). After
normalization, we obtain
\begin{equation}\label{eq:prewavelet-congruence}
  \begin{gathered}
  D=\operatorname{diag}(S_{11},\ldots,S_{NN}),\qquad
  Q_{\rm pw}=TD^{-1/2},\qquad
  B=Q_{\rm pw}^{\mathsf T}\widetilde A Q_{\rm pw},\\
  \bm g=Q_{\rm pw}^{\mathsf T}\bm b,\qquad
  B\bm z=\bm g,\qquad \bm u=Q_{\rm pw}\bm z .
  \end{gathered}
\end{equation}
Before screening, the two expansions represent the same function,
\(\sum_i u_i\Phi_i=\sum_j z_j\psi_j/\sqrt{D_{jj}}\).
The conjugate gradient (CG) method applied to \(B\) is equivalent to
Jacobi-preconditioned CG applied to \(S\). We keep the unit diagonal
and use the geometric test to decide which off-diagonal entries to compute.

\subsubsection{A priori compression by geometric screening}
On the unit box, the one-dimensional factor
\(\psi_i^{(k)}\) of \(\psi_i\) in the \(k\)th coordinate
direction has level \(\ell_{ik}\) and node index \(m_{ik}\).
Thus,
\[
  \psi_i(\bm x)=\prod_{k=1}^d\psi_i^{(k)}(x_k),\qquad
  \psi_i^{(k)}=q_{\ell_{ik},m_{ik}}.
\]
By \eqref{eq:trial-spaces}, the first sparse-grid level at
which \(\psi_i\) appears is
\[
  g_i=\min\{n:\bm\ell_i\in\mathcal I_{n,d}\}
  =\sum_{k=1}^d\ell_{ik}-d+1,
  \qquad \bm\ell_i=(\ell_{i1},\ldots,\ell_{id}).
\]
Fix an integer \(p_0\ge0\). We include the diagonal in the candidate
set, along with the entire row and column for each index with
\(g_i\le p_0\). When \(p_0=0\), no level is protected.
For each remaining pair, we compare \(\psi_i^{(k)}\) and \(\psi_j^{(k)}\)
in each direction \(k\). If the levels differ, let \(q_{\rm f}\) and
\(q_{\rm c}\) denote the finer and coarser factors, respectively.
For a zero-extended factor \(q\), let \(\Sigma(q)\) denote its closed
support and \(\mathcal K(q)\) its set of knots, including both support endpoints.
\[
  \Sigma(q)=\operatorname{supp}q,\qquad
  \mathcal K(q)=\{x:q'(x^-)\ne q'(x^+)\},\qquad
  \operatorname{dist}(S,T)=\min_{x\in S,\,y\in T}|x-y|.
\]
Let \(h_{\rm c}=\max(2^{-\ell_{ik}},2^{-\ell_{jk}})\) and
\(h_{\rm f}=\min(2^{-\ell_{ik}},2^{-\ell_{jk}})\).
Given \(\rho\ge0\), we use \(\chi_k(i,j)\) to indicate whether the pair
passes the test in direction \(k\). We set \(\rho=0\) in the experiments,
so either distance test requires the two sets to intersect, possibly at a
single point. With \(\mathbf 1_E\) denoting the indicator of \(E\), we
define
\begin{equation}\label{eq:wavelet-geometric-tests}
 \chi_k(i,j)=
 \begin{cases}
 1,
  &\text{both factors are of boundary type},\\
 \mathbf 1_{\{\operatorname{dist}(\Sigma(q_{\rm f}),\mathcal K(q_{\rm c}))\le\rho h_{\rm f}\}},
  &\ell_{ik}\ne\ell_{jk},\quad\text{interior }q_{\rm f},\\
 \mathbf 1_{\{\operatorname{dist}(\Sigma(\psi_i^{(k)}),\Sigma(\psi_j^{(k)}))\le\rho h_{\rm c}\}},
  &\text{otherwise}.
 \end{cases}
\end{equation}
An unprotected off-diagonal pair qualifies only if it passes the test in
every direction. Thus
\[
 \Gamma_{ij}=
 \begin{cases}
 1,&i=j\ \text{or}\ \min(g_i,g_j)\le p_0,\\
 \displaystyle\prod_{k=1}^{d}\chi_k(i,j),&\text{otherwise}.
 \end{cases}
\]
For example, consider two basis functions on the square with level vectors
\((3,4)\) and \((4,3)\). Both first appear at level 6. For \(p_0=4\), the
pair qualifies if and only if \(\chi_1(i,j)=\chi_2(i,j)=1\). The second
function is finer in \(x\) and the first in \(y\).

For boundary integral operators, wavelet compression
methods use the distance between the support of a fine
wavelet and the singular support of a coarser
wavelet~\cite{dahmen-harbrecht-schneider-2006,harbrecht-rickenbach}.
When \(\rho=0\), the second line of \eqref{eq:wavelet-geometric-tests}
requires \(\Sigma(q_{\rm f})\) to contain a knot of \(q_{\rm c}\).
Otherwise \(q_{\rm c}(x)=a+bx\) throughout the support. The two vanishing
moments of \(q_{\rm f}\) then give
\[
 (q_{\rm f},q_{\rm c})_{L^2(\mathbb R)}
 =\int_{\Sigma(q_{\rm f})}q_{\rm f}(x)(a+bx)\,dx
 =a\int_{\mathbb R}q_{\rm f}(x)\,dx+b\int_{\mathbb R}xq_{\rm f}(x)\,dx=0 .
\]
The corresponding stiffness entry may still be nonzero. For well-separated
supports, screening relies on the decay of this entry with distance.

Consider two disjoint supports of diameters \(h_\lambda,h_\mu\) and
separation \(r>0\). Assume that each \(\psi_\nu\), \(\nu=\lambda,\mu\), is
orthogonal to all polynomials of total degree below the nonnegative integer
\(p_\nu\). A Taylor expansion of the kernel gives
\[
 |a(\psi_\lambda,\psi_\mu)|\lesssim
 \frac{h_\lambda^{p_\lambda}h_\mu^{p_\mu}}
      {r^{d+2s+p_\lambda+p_\mu}}
 \|\psi_\lambda\|_{L^1}\|\psi_\mu\|_{L^1}.
\]

\subsubsection{A posteriori compression by thresholding}
We retain an off-diagonal candidate \(B_{ij}\) together with \(B_{ji}\)
if and only if \(|B_{ij}|>\tau\), where \(0\le\tau<1\).
We apply the same threshold even when \(i\ne j\) and \(\min(g_i,g_j)\le p_0\). The diagonal entries remain equal to one. Thus,
\begin{equation}\label{eq:wavelet-screened-threshold}
 (B_{\Gamma,\tau})_{ij}=
 \begin{cases}
 1,&i=j,\\
 B_{ij},&i\ne j,\quad \Gamma_{ij}=1,\quad |B_{ij}|>\tau,\\
 0,&\text{otherwise}.
 \end{cases}
\end{equation}

\begin{theorem}[Linear bound on the number of candidate pairs]\label{thm:screening-complexity}
On the unit box, fix the dimension \(d\), the screening radius \(\rho\ge0\) and the protection level \(p_0\ge0\). For every sparse-grid level \(n\ge1\) and threshold \(0\le\tau<1\),
\[
 N_{\mathrm{SG}}\le \operatorname{nnz}(B_{\Gamma,\tau})
 \le \#\{(i,j):\Gamma_{ij}=1\}
 \le C_{d,\rho,p_0}N_{\mathrm{SG}} .
\]
Here \(\operatorname{nnz}\) denotes the number of nonzero entries in a matrix.
We count both nonzero entries and candidate pairs over the entire
matrix, including the diagonal and both triangles.
\end{theorem}
\begin{proof}
We first consider one coordinate direction. At level \(\ell\), the distance
between consecutive odd-indexed nodes is \(2h_\ell\), where \(h_\ell=2^{-\ell}\).
By \eqref{eq:prewavelet-mask}, every point in the support of a factor lies within \(3h_\ell\)
of its node. Each factor has at most seven knots, including the
two endpoints of its support. Both bounds also hold for the
scaling function.

Fix a factor at level \(a\). We count how many factors at level \(b\ge a\)
can pass the test in \eqref{eq:wavelet-geometric-tests} with this fixed factor.
If \(a=b\), an interior prewavelet can pass the test only if its node
is at most \((6+\rho)h_b\) from the fixed node. This gives at most \(7+\rho\) choices.
If \(a<b\), the knot test requires the node of the interior prewavelet
to lie within \((3+\rho)h_b\) of some knot of the fixed factor. For each knot,
there are at most \(4+\rho\) choices. In addition, there are at most
two boundary-type factors. In either case, we have at most
\(K_\rho=2+7(4+\rho)\) choices at level \(b\). This bound is independent of the
level difference \(b-a\).

There are \(N_{\bm\ell}=2^{|\bm\ell|_1-d}\) basis functions with level vector \(\bm\ell\).
Let \(c_{\bm\ell,\bm\ell'}\) denote the number of ordered pairs of basis functions
with level vectors \(\bm\ell,\bm\ell'\) that pass the tests in all \(d\) directions.
In direction \(k\), we can choose the factor at level \(\min(\ell_k,\ell'_k)\) in
\(2^{\min(\ell_k,\ell'_k)-1}\) ways. With this factor fixed, we can choose the other factor in
at most \(K_\rho\) ways. Multiplying these counts over the
coordinate directions gives
\[
 c_{\bm\ell,\bm\ell'}\le K_\rho^d
 \prod_{k=1}^d 2^{\min(\ell_k,\ell'_k)-1}
 = K_\rho^d\sqrt{N_{\bm\ell}N_{\bm\ell'}}\,
   2^{-\|\bm\ell-\bm\ell'\|_1/2}.
\]
We sum over all pairs of level vectors and use
\(2\sqrt{N_{\bm\ell}N_{\bm\ell'}}\le N_{\bm\ell}+N_{\bm\ell'}\).
By symmetry, the two terms on the right give the same sum.
Extending the range of \(\bm r=\bm\ell'-\bm\ell\) to
\(\mathbb Z^d\) gives
\[
 \sum_{\bm\ell,\bm\ell'\in\mathcal I_{n,d}} c_{\bm\ell,\bm\ell'}
 \le K_\rho^d\!
 \sum_{\bm\ell\in\mathcal I_{n,d}}N_{\bm\ell}
 \sum_{\bm r\in\mathbb Z^d}2^{-\|\bm r\|_1/2}
 = K_\rho^d(3+2\sqrt{2})^d N_{\mathrm{SG}} .
\]
The number \(P\) of protected indices is bounded independently
of \(n\), since \(g_i\le p_0\) implies \(|\bm\ell_i|_1\le p_0+d-1\). Including the protected rows
and columns and the diagonal adds at most \((2P+1)N_{\mathrm{SG}}\) pairs.
By \eqref{eq:wavelet-screened-threshold}, we retain all diagonal entries, and every nonzero
entry corresponds to a candidate pair.
\end{proof}

\begin{lemma}[Stability of the compressed system]\label{lem:compression-perturbation}
Suppose that \(B\) is symmetric positive definite and let \(\Delta=B_{\Gamma,\tau}-B\).
If \(\delta=\|B^{-1/2}\Delta B^{-1/2}\|_2<1\), then \(B_{\Gamma,\tau}\) is positive definite.
For the same nonzero load vector \(\bm g\), consider the two systems
\(B\bm z=\bm g\) and \(B_{\Gamma,\tau}\bm z_\Delta=\bm g\). The coefficient vectors of the two solutions in the
hat basis, \(\bm u=Q_{\rm pw}\bm z\) and \(\bm u_\Delta=Q_{\rm pw}\bm z_\Delta\), satisfy
\[
 \frac{\|\bm u_\Delta-\bm u\|_{\widetilde A}}
      {\|\bm u\|_{\widetilde A}}\le\frac{\delta}{1-\delta}.
\]
\end{lemma}
\begin{proof}
Let \(F=B^{-1/2}\Delta B^{-1/2}\). All eigenvalues of \(I+F\) lie in the interval \([1-\delta,1+\delta]\).
Subtracting the two systems and rearranging, we obtain \(B^{1/2}(\bm z_\Delta-\bm z)=-(I+F)^{-1}F B^{1/2}\bm z\).
It also follows from \eqref{eq:prewavelet-congruence} that \(\|Q_{\rm pw}\bm v\|_{\widetilde A}=\|B^{1/2}\bm v\|_2\).
\end{proof}

\subsection{Shared stencils and matrix-free multiplication}\label{sec:combined-compression}
For each translation class of candidate pairs, we compute one normalized
entry. We store it only if its magnitude exceeds \(\tau\).

\paragraph{One-dimensional heat pairings}
Fix a coordinate direction and a time quadrature node \(t_q\).
By \eqref{eq:prewavelet-mask}, we can write each prewavelet
as a linear combination of at most five hat functions. We can
therefore compute the heat pairing of two prewavelets by taking
a weighted sum of at most 25 heat pairings between hats.

Given \(\ell\le\ell'\) and \(i,j\in\mathbb Z\), we write
\(\varphi_{\ell,i}(x)=(1-|2^\ell x-i|)_+\) for the hat function
on the real line.
In units of the finer mesh width \(2^{-\ell'}\), the signed displacement
between the centers of the two hats is \(r=2^{\ell'-\ell}i-j\).
With the heat kernel \(g_t\) defined in Section~\ref{sec:heat}, we set
\begin{equation}\label{eq:level-pair-stencil}
 \begin{aligned}
 F_{\ell,\ell'}(r;t)
 &\coloneqq \iint_{\mathbb R^2}\varphi_{\ell,i}(x)\,g_t(x-z)\,\varphi_{\ell',j}(z)\,dz\,dx\\
 &=\iint_{\mathbb R^2}\varphi_{\ell,0}(u)\,g_t(u-v+2^{-\ell'}r)\,\varphi_{\ell',0}(v)\,dv\,du .
 \end{aligned}
\end{equation}
Once we fix the levels \(\ell,\ell'\) and the time \(t\), the value of this
integral depends only on the displacement \(r\).

Let \(c_a,c'_b\) denote the mask coefficients in the expansions
\(q_{\ell,i}=\sum_a c_a\varphi_{\ell,i+a}\) and \(q_{\ell',j}=\sum_b c'_b\varphi_{\ell',j+b}\), respectively.
If we shift the two hat indices by \(a\) and \(b\), respectively,
the displacement in fine-grid units becomes \(r+2^{\ell'-\ell}a-b\). Thus, we have
\[
 \bigl(q_{\ell,i},g_{t_q}*q_{\ell',j}\bigr)_{L^2(\mathbb R)}
 =\sum_{a,b}c_a c'_b\,
 F_{\ell,\ell'}\bigl(r+2^{\ell'-\ell}a-b;t_q\bigr).
\]
By reflection symmetry, \(F_{\ell,\ell'}(-r;t)=F_{\ell,\ell'}(r;t)\).
Starting from the finest-grid stencil, we can compute all these pairings by
the following recurrences.
\begin{lemma}[Restriction on dyadic grids]\label{lem:dyadic}
Let \(t>0\) and \(\ell<\ell'\), and set \(a=2^{\ell'-\ell-1}\). Then
\begin{equation}\label{eq:dyadic-heat-stencil}
 F_{\ell,\ell'}(r;t)=F_{\ell+1,\ell'}(r;t)
 +\tfrac12\big[F_{\ell+1,\ell'}(r-a;t)+F_{\ell+1,\ell'}(r+a;t)\big].
\end{equation}
When the two levels are equal, we have the recurrence
\[
 F_{\ell,\ell}(r;t)=F_{\ell,\ell+1}(2r;t)
 +\tfrac12\big[F_{\ell,\ell+1}(2r-1;t)+F_{\ell,\ell+1}(2r+1;t)\big].
\]
Both identities also hold for the corresponding entries of
\(M_\alpha\) and \(M_\alpha-H_\alpha(t)\).
\end{lemma}
\begin{proof}
The nodal hat functions satisfy the refinement identity
\[
 \varphi_{\ell,i}=\tfrac12\varphi_{\ell+1,2i-1}+
                  \varphi_{\ell+1,2i}+\tfrac12\varphi_{\ell+1,2i+1}.
\]
When \(\ell<\ell'\), we use this identity to expand the first hat function
in \eqref{eq:level-pair-stencil}. The displacements in the three terms are \(r-a,r,r+a\) in units
of the finer mesh width. Equation~\eqref{eq:dyadic-heat-stencil} then follows by linearity.
When the two levels are equal, we expand the second hat function.
In units of the next finer mesh width, the three displacements
are now \(2r+1,2r,2r-1\). This gives the second recurrence.
\end{proof}
Let \(\ell_{\max}\) denote the finest level of the one-dimensional hat functions.
At each quadrature node \(t_q\), we first compute \(F_{\ell_{\max},\ell_{\max}}(\cdot;t_q)\) using \eqref{eq:level-pair-stencil}.
For each \(\ell'=\ell_{\max},\ldots,2\), we use the first identity in Lemma~\ref{lem:dyadic} to compute
the stencils for unequal levels in decreasing order of \(\ell\).
We then use the second identity to obtain the equal-level
stencil \(F_{\ell'-1,\ell'-1}\) from \(F_{\ell'-1,\ell'}\).

At each time node, computing the finest-level stencil requires
\(O(2^{\ell_{\max}})\) evaluations. The work and storage required for the
restriction steps are both \(O(\ell_{\max}2^{\ell_{\max}})\). On the square and the cube,
we have \(\ell_{\max}=n\). On the square enclosing the L-shaped domain,
we have \(\ell_{\max}=n+1\).

\paragraph{Stiffness matrix entry for a pair of prewavelets}
For two prewavelets \((\psi_i,\psi_j)\), let \(m_{ij}^{(k)}\) and \(h_{ij}^{(k)}(t)\) denote the mass and heat
pairings in direction \(k\), respectively. Thus,
\[
 m_{ij}^{(k)}=\bigl(\psi_i^{(k)},\psi_j^{(k)}\bigr)_{L^2(\mathbb R)},\qquad
 h_{ij}^{(k)}(t)=\bigl(\psi_i^{(k)},g_t*\psi_j^{(k)}\bigr)_{L^2(\mathbb R)} .
\]
We apply the prewavelet masks to the numerical heat stencil to obtain
\(\widetilde h_{ij}^{(k)}(t_q)\) and to the exact hat mass entries to
obtain \(m_{ij}^{(k)}\). We then multiply the one-dimensional pairings over
all directions as in \eqref{eq:separation}. Substitution into
\eqref{eq:discrete-heat} gives
\begin{equation}\label{eq:pw-stiffness-entry}
 S_{ij}=S_{ij}^{\mathrm{small}}
 +\sum_{q=1}^R w_q\!
 \left[\prod_{k=1}^d m_{ij}^{(k)}
       -\prod_{k=1}^d\widetilde h_{ij}^{(k)}(t_q)\right]
 +S_{ij}^{\mathrm{large}} .
\end{equation}
The two tail matrices satisfy \(S^e=T^{\mathsf T}\widetilde A_e T\) for
\(e\in\{\mathrm{small},\mathrm{large}\}\). When \(t_q<10^{-2}\), we apply
the same recurrences to \(M_\alpha-H_\alpha(t_q)\) and then evaluate the
difference in brackets as in Section~\ref{sec:small-time}. From
\eqref{eq:prewavelet-congruence} we obtain
\[
 D_{ii}=S_{ii},\qquad B_{ij}=\frac{S_{ij}}{\sqrt{D_{ii}D_{jj}}},\qquad B_{ii}=1 .
\]

\paragraph{Translation classes}
For each of the \(N\) basis functions \(\psi_i\) on the unit box, let \(\ell_{ik}\) and \(\kappa_{ik}\) denote the level and mask type of its factor in direction \(k\). Define an equivalence relation on \(\{1,\ldots,N\}\) by
\[
 i\sim i'
 \quad\Longleftrightarrow\quad
 (\ell_{ik},\kappa_{ik})=(\ell_{i'k},\kappa_{i'k})
 \quad \forall\, k=1,\ldots,d .
\]
Choose a row group \(I\) and a column group \(J\) from the equivalence classes of \(\sim\). Let \(\bm x_i\) be the grid node associated with \(\psi_i\), with coordinates \(x_{i,k}=2^{-\ell_{ik}}m_{ik}\). The positions in \(I\times J\) that lie above the diagonal and have
displacement \(\bm\delta\) form the translation class
\[
 \mathcal C(I,J,\bm\delta)
 =\{(i,j)\in I\times J:\ i<j,\quad \bm x_i-\bm x_j=\bm\delta\}.
\]

\begin{lemma}[One stencil coefficient per translation class]\label{lem:translation}
Whether we integrate exactly in time or use the time quadrature
rule, any two positions in the same translation class satisfy
\[
 (i,j),(i',j')\in\mathcal C
 \quad\Longrightarrow\quad
 \Gamma_{ij}=\Gamma_{i'j'},\qquad B_{ij}=B_{i'j'} .
\]
\end{lemma}
\begin{proof}
The two pairs have the same relative displacement, so \(\bm x_{i'}-\bm x_i=\bm x_{j'}-\bm x_j\). Translating both prewavelets in \((\psi_i,\psi_j)\) by this common
vector gives \((\psi_{i'},\psi_{j'})\). This translation leaves the mass and heat
pairings, the two tail contributions and the diagonal
normalization factors unchanged. It also preserves the distances
between supports and the distances from supports to knots
used in the geometric tests. The levels of the factors remain
unchanged.
\end{proof}

\paragraph{Locating and applying a shared stencil coefficient}
From each candidate translation class \(\mathcal C\), we choose one pair
of indices \((i_0,j_0)\). We compute the corresponding stiffness entry
using \eqref{eq:pw-stiffness-entry} and normalize it to obtain
\[
 w_{\mathcal C}=B_{i_0j_0}=B_{ij}\qquad ((i,j)\in\mathcal C).
\]
If \(|w_{\mathcal C}|>\tau\), we store this coefficient only once.
In row \(i\in I\), the position in column \(j\) belongs to this class
if and only if \(j\in J\), \(j>i\) and \(\bm x_j=\bm x_i-\bm\delta\).

To compute \(\bm y=B_{\Gamma,\tau}\bm x\), we first set \(\bm y=\bm x\) since all diagonal entries
are one. We then make the following symmetric updates at every
position in each retained translation class
\[
 y_i\gets y_i+w_{\mathcal C}x_j,\qquad
 y_j\gets y_j+w_{\mathcal C}x_i
 \qquad ((i,j)\in\mathcal C).
\]
Let \(U_\Gamma\) denote the number of off-diagonal translation classes
that pass the geometric test, and let \(U_{\Gamma,\tau}\) denote the number
of these classes that also satisfy \(\lvert w_{\mathcal C}\rvert>\tau\). For fixed \(d\), given the one-dimensional factors and index sequences, the costs are
\[
 \underbrace{O\!\left(R(N_{\mathrm{SG}}+U_\Gamma)\right)}_{\text{diagonals and representatives}},\qquad
 \underbrace{O(U_{\Gamma,\tau})}_{\text{stencil storage}},\qquad
 \underbrace{O\!\left(\operatorname{nnz}(B_{\Gamma,\tau})\right)}_{\text{one product}}.
\]
To each of the \(U_\Gamma\) classes we can assign a distinct candidate above the diagonal. On the unit box, Theorem~\ref{thm:screening-complexity} thus implies \(U_{\Gamma,\tau}\le U_\Gamma=O(N_{\mathrm{SG}})\) for fixed \(d,\rho,p_0\). The diagonal and one representative per class cost \(O(R N_{\mathrm{SG}})\) to evaluate. Both the storage for the stencils and the work per product are \(O(N_{\mathrm{SG}})\).

Using this product in CG, we solve \(B_{\Gamma,\tau}\bm z_\Delta=\bm g\) and recover the screened solution in hat coordinates as \(\bm u_\Delta=Q_{\rm pw}\bm z_\Delta\).
\section{Numerical experiments on the square}\label{sec:experiments}

Unless otherwise stated, we set \(f=1\) with zero exterior data on
the square, the L-shaped domain and the cube. We write PW and SPW for
the prewavelet discretizations without and with screening, respectively.
Full PW uses the nodal FFT for matrix-vector products and
the diagonal of the prewavelet stiffness matrix for
preconditioning (Section~\ref{sec:full-fft}). Sparse SPW uses
the shared stencils in Section~\ref{sec:combined-compression}.

For each domain and value of \(s\), both solvers use the same time
quadrature. In the convergence and timing tests, we start PCG from
zero with a relative residual tolerance of \(10^{-6}\). We measure the
relative residual in nodal coordinates for Full PW and in diagonally scaled
prewavelet coordinates for Sparse SPW.

On nested meshes, let \(\bm e=\bm u_{\rm ref}-P_h\bm u_h\) denote the
difference between the reference and computed solutions at the nodes
of the reference grid. Let \(M_{\rm ref}\) and \(\widetilde A_{\rm ref}\)
denote the consistent mass matrix and the quadrature stiffness matrix
on this grid, respectively. The relative \(L^2\) and energy errors are
\[
  e_2=\frac{\|\bm e\|_{M_{\rm ref}}}
  {\|\bm u_{\rm ref}\|_{M_{\rm ref}}},
  \qquad
  e_a=\frac{\|\bm e\|_{\widetilde A_{\rm ref}}}
  {\|\bm u_{\rm ref}\|_{\widetilde A_{\rm ref}}},
  \qquad
  \|\bm v\|_G^2=\bm v^T G\bm v .
\]
We report \(L^2\) errors on all three domains and energy errors on
the two planar domains. For nonnested meshes on the cube, we compute
the \(L^2\) inner product on the common refinement.

We timed the Cartesian solvers in MATLAB R2024b on an Intel Core
Ultra 9 275HX processor, using one thread in two dimensions and ten
on the cube. The C++ routine for the shared-stencil product ran serially.
With the quadrature rule fixed, we timed setup, one solve and coefficient
recovery together. For \(s=1/2\), we report the median of three runs.
We count storage for the operator data and one double-precision load
vector, excluding temporary workspace and PCG vectors.

\subsection{Effect of the basis on PCG iterations and cost}\label{sec:basis-pcg}
For each grid and level in Table~\ref{tab:basis-pcg}, the trial space, load and quadrature are fixed. Both full-grid solvers use the same nodal FFT and residual test. We apply Jacobi preconditioning in the nodal hat basis (Hats) or the prewavelet basis (PW). On sparse grids, the Hats and PW columns correspond to the same uncompressed operator in different bases. SPW uses the shared stencils with $(\rho,p_0,\tau)=(0,3,10^{-5})$. Each sparse solver checks the residual in its diagonally scaled coordinates. Each timed run builds the operator and its preconditioner for the chosen basis.

\begin{table}[htbp]\centering\small
\setlength{\tabcolsep}{3.5pt}
\begin{tabular}{@{}rr@{\hspace{1em}}rrr@{\hspace{1em}}rrr@{\hspace{1em}}rrr@{}}\toprule
 &  & \multicolumn{3}{c}{Hats} & \multicolumn{3}{c}{PW} & \multicolumn{3}{c}{SPW}\\
\cmidrule(lr){3-5}\cmidrule(lr){6-8}\cmidrule(lr){9-11}
$n$ & DOFs & Iter. & Setup (s) & Solve (s) & Iter. & Setup (s) & Solve (s) & Iter. & Setup (s) & Solve (s)\\\midrule
\multicolumn{11}{@{}l}{\emph{Square, full grid}}\\
5 & 961 & 13 & 0.0153 & 0.00371 & 19 & 0.0192 & 0.00258 & \multicolumn{3}{c}{---}\\
10 & 1\,046\,529 & 80 & 0.526 & 10.86 & 23 & 0.533 & 3.984 & \multicolumn{3}{c}{---}\\
\addlinespace[2pt]
\multicolumn{11}{@{}l}{\emph{Square, sparse grid}}\\
6 & 321 & 42 & 0.280 & 0.290 & 15 & 0.312 & 0.115 & 15 & 0.0247 & 0.000385\\
9 & 4\,097 & 131 & 0.429 & 11.02 & 18 & 0.462 & 1.713 & 18 & 0.0890 & 0.00765\\
\addlinespace[2pt]
\multicolumn{11}{@{}l}{\emph{Cube, full grid}}\\
6 & 250\,047 & 19 & 0.128 & 0.419 & 25 & 0.145 & 0.777 & \multicolumn{3}{c}{---}\\
7 & 2\,048\,383 & 27 & 0.554 & 4.742 & 27 & 0.562 & 6.576 & \multicolumn{3}{c}{---}\\
8 & 16\,581\,375 & 39 & 4.038 & 58.47 & 28 & 4.146 & 58.92 & \multicolumn{3}{c}{---}\\
\addlinespace[2pt]
\multicolumn{11}{@{}l}{\emph{Cube, sparse grid}}\\
5 & 351 & 38 & 0.177 & 0.193 & 16 & 0.185 & 0.0919 & 16 & 0.0272 & 0.000566\\
7 & 2\,815 & 162 & 0.387 & 15.62 & 19 & 0.409 & 1.933 & 19 & 0.140 & 0.00750\\
\bottomrule\end{tabular}
\caption{PCG iterations and median setup and solve times (seconds, three runs) at $s=1/2$ and $f=1$. Each row compares bases on the same grid. Hats are nodal on full grids and hierarchical on sparse grids. PW and SPW denote the unscreened and screened prewavelet discretizations, respectively.}\label{tab:basis-pcg}
\end{table}

On the square at full-grid level 10, switching from Hats to PW reduces the iteration count from 80 to 23 and the time for setup and one solve from 11.37 to 4.51~s. On the cube at sparse-grid level 7, changing basis in the uncompressed operator reduces the iteration count from 162 to 19 and the solve time from 15.62 to 1.93~s. With screening and shared stencils, 19 iterations take 0.0075~s.

On the full grids of the cube (64 time nodes), PCG with nodal hats
took 19, 27 and 39 iterations on grids with \(64^3\), \(128^3\) and
\(256^3\) cells, respectively. With prewavelets it took 25, 27 and 28
iterations. On the finest grid the solve times were nearly the same
(58.47 and 58.92~s). The extra cost of applying \(W^{\mathsf T}\) and
\(W\) in place of scalar Jacobi scaling roughly offset the time saved
by taking eleven fewer iterations. Based on the fine-grid iteration
counts in Table~\ref{tab:basis-pcg}, we use prewavelets on both grids
in the comparisons that follow.

\subsection{Square-grid convergence}\label{sec:square-accuracy}
For $s=0.25,0.50,0.75$, we compare full-grid levels 2--11 and sparse-grid levels 3--12 with an independently computed level-12 full-grid reference solution. Full PW and Sparse SPW use ten log-time panels with eight Gauss points each, $T_0=2^{-24}/128$ and tail tolerance $10^{-8}$. Sparse SPW uses $\rho=0$, $p_0=4$ and $\tau=10^{-7}$. The reference rule uses six Gauss points per panel of log-width at most one, giving 174, 168 and 168 nodes, respectively.

\begin{figure}[htbp]\centering
\begin{tikzpicture}
\begin{groupplot}[group style={group size=3 by 2,horizontal sep=.92cm,vertical sep=.50cm},
scale only axis,width=.263\linewidth,height=2.35cm,
xmode=log,ymode=log,xmin=5,xmax=8000000,xtick={100,10000,1000000},
grid=major,tick label style={font=\footnotesize},title style={font=\small},label style={font=\small},
insetlegend]
\nextgroupplot[title={$s=0.25$},xticklabels={},ylabel={Rel. energy diff.},legend image post style={xscale=.7},
  legend style={at={(.984,.98)},anchor=north east,nodes={inner xsep=1pt,inner ysep=.5pt}}]
\addplot[fullgrid] table[x=N,y=eA] {data/square_full_025.dat};
\addplot[sparsegrid] table[x=N,y=eA] {data/square_sparse_025.dat};
\addplot[black,densely dotted,thick] table[x=N,y=eA] {data/square_ref_025.dat};
\legend{Full PW,Sparse SPW,$u_{11}-u_{12}$}
\nextgroupplot[title={$s=0.50$},xticklabels={}]
\addplot[fullgrid] table[x=N,y=eA] {data/square_full_050.dat};
\addplot[sparsegrid] table[x=N,y=eA] {data/square_sparse_050.dat};
\addplot[black,densely dotted,thick] table[x=N,y=eA] {data/square_ref_050.dat};
\nextgroupplot[title={$s=0.75$},xticklabels={}]
\addplot[fullgrid] table[x=N,y=eA] {data/square_full_075.dat};
\addplot[sparsegrid] table[x=N,y=eA] {data/square_sparse_075.dat};
\addplot[black,densely dotted,thick] table[x=N,y=eA] {data/square_ref_075.dat};
\nextgroupplot[xlabel={DOFs},ylabel={Rel. $L^2$ diff.}]
\addplot[fullgrid] table[x=N,y=e2] {data/square_full_025.dat};
\addplot[sparsegrid] table[x=N,y=e2] {data/square_sparse_025.dat};
\addplot[black,densely dotted,thick] table[x=N,y=e2] {data/square_ref_025.dat};
\nextgroupplot[xlabel={DOFs}]
\addplot[fullgrid] table[x=N,y=e2] {data/square_full_050.dat};
\addplot[sparsegrid] table[x=N,y=e2] {data/square_sparse_050.dat};
\addplot[black,densely dotted,thick] table[x=N,y=e2] {data/square_ref_050.dat};
\nextgroupplot[xlabel={DOFs}]
\addplot[fullgrid] table[x=N,y=e2] {data/square_full_075.dat};
\addplot[sparsegrid] table[x=N,y=e2] {data/square_sparse_075.dat};
\addplot[black,densely dotted,thick] table[x=N,y=e2] {data/square_ref_075.dat};
\end{groupplot}
\end{tikzpicture}
\caption{Convergence on the square. The horizontal dotted line in each panel gives $\|u_{11}-u_{12}\|/\|u_{12}\|$ for the full-grid solutions on levels 11 and 12, in the norm indicated on the vertical axis.}\label{fig:accuracy}
\end{figure}
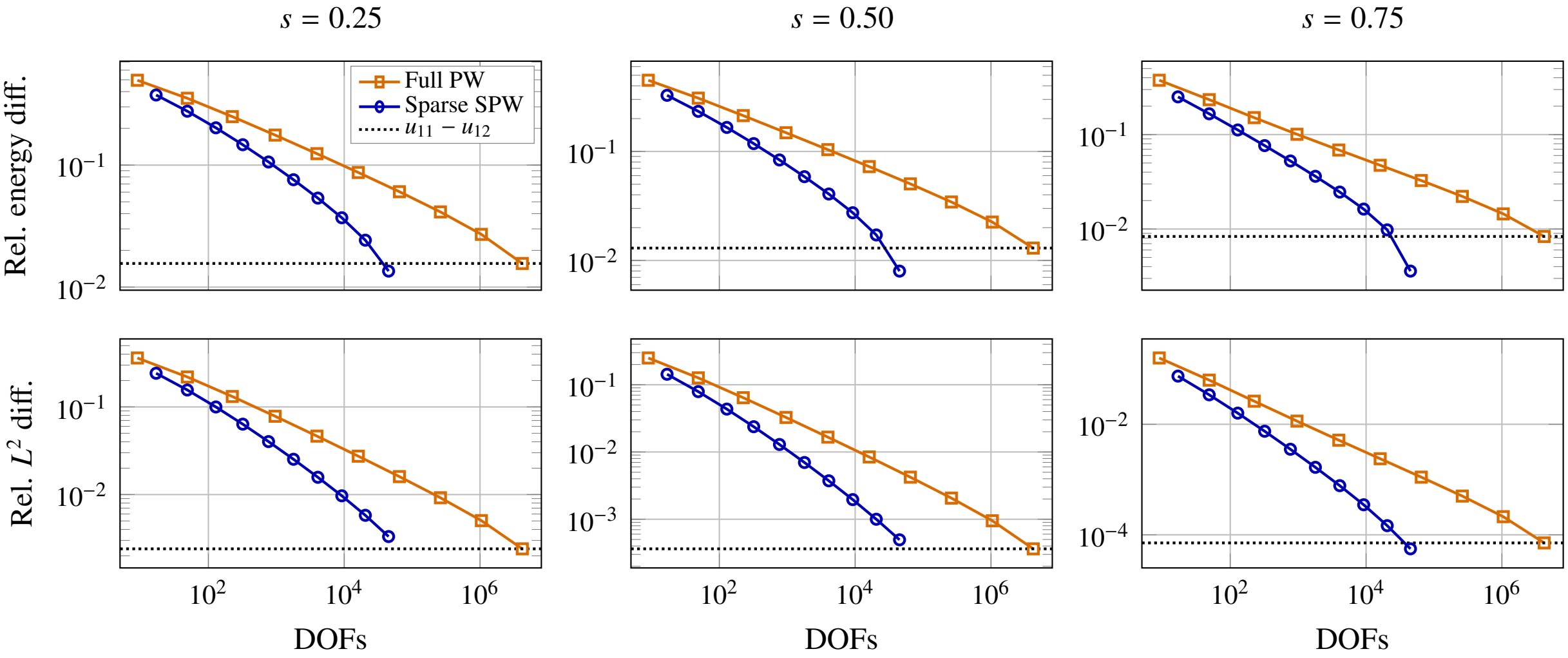

For both discretizations the differences from the reference decrease in both norms under refinement (Figure~\ref{fig:accuracy}). At 49 degrees of freedom (full-grid level 3 and sparse-grid level 4), the sparse-grid solution is closer to the reference in both norms for all three orders.

At sparse-grid level 12 with $s=1/2$, we fix the screening parameters
and use a PCG tolerance of $10^{-12}$. Increasing the number of time
nodes from 80 to 168 changes the solution by $5.118\times10^{-10}$
in relative $L^2$ norm.

\FloatBarrier
\subsection{Storage and solution time}\label{sec:compression-experiments}
At $s=1/2$ and a relative $L^2$ difference near $10^{-3}$, sparse-grid level 11 uses 20\,481 unknowns and full-grid level 10 uses 1\,046\,529. Setup and one solve take 0.389~s with Sparse SPW and 4.510~s with Full PW, a factor of 11.6 (Table~\ref{tab:square-timing}).

\begin{table}[htbp]\centering\small
\setlength{\tabcolsep}{5pt}
\begin{tabular}{@{}rrrrrrrr@{}}\toprule
$n$ & DOFs & $e_2$ & Iter. & Setup (s) & Solve (s) & Total (s) & MiB\\\midrule
\multicolumn{8}{@{}l}{\emph{Sparse SPW, shared stencil}}\\
7 & 769 & $1.293\times10^{-2}$ & 17 & 0.0317 & 0.00222 & 0.0340 & 1.76\\
8 & 1\,793 & $6.979\times10^{-3}$ & 18 & 0.0508 & 0.00686 & 0.0572 & 4.14\\
9 & 4\,097 & $3.728\times10^{-3}$ & 18 & 0.0840 & 0.0162 & 0.100 & 8.53\\
10 & 9\,217 & $1.958\times10^{-3}$ & 19 & 0.155 & 0.0411 & 0.197 & 15.98\\
11 & 20\,481 & $9.995\times10^{-4}$ & 19 & 0.298 & 0.0899 & 0.389 & 28.45\\
12 & 45\,057 & $4.946\times10^{-4}$ & 19 & 0.625 & 0.190 & 0.816 & 50.23\\
\midrule
\multicolumn{8}{@{}l}{\emph{Full PW, FFT}}\\
6 & 3\,969 & $1.662\times10^{-2}$ & 20 & 0.0201 & 0.00477 & 0.0247 & 0.23\\
7 & 16\,129 & $8.427\times10^{-3}$ & 21 & 0.0215 & 0.0312 & 0.0527 & 0.90\\
8 & 65\,025 & $4.224\times10^{-3}$ & 22 & 0.0328 & 0.167 & 0.202 & 3.57\\
9 & 261\,121 & $2.063\times10^{-3}$ & 23 & 0.149 & 0.850 & 0.999 & 14.15\\
10 & 1\,046\,529 & $9.489\times10^{-4}$ & 23 & 0.533 & 3.984 & 4.510 & 56.35\\
11 & 4\,190\,209 & $3.630\times10^{-4}$ & 24 & 2.070 & 17.80 & 19.87 & 224.79\\
\bottomrule\end{tabular}
\caption{Square, $s=1/2$ and $f=1$. For $e_2$, the reference is the
full-grid solution at level 12. We report separate medians over three
runs for setup, one solve and their total. Storage includes the operator,
the basis transform and one load vector.}\label{tab:square-timing}
\end{table}

At this accuracy, sparse-grid level 11 requires 28.45~MiB and full-grid level 10 requires 56.35~MiB. The full grid uses less memory in the four coarser comparisons, which pair sparse-grid levels 7--10 with full-grid levels 6--9.

On sparse-grid level 12 the screened matrix has 26\,114\,897 nonzeros. The unit diagonal is implicit, and the remaining entries require just 1\,132\,488 stored stencil coefficients, one per retained translation class.

\FloatBarrier
\section{Experiments on the L-shaped domain, the cube and the ball}\label{sec:experiments-2}
We set \(s=1/2\) throughout. We compare Full PW and Sparse SPW on
the L-shaped domain and the cube. On the five-dimensional ball we use
three exact solutions to test a polar sparse grid.

\subsection{L-shaped domain}\label{sec:ldomain-experiments}
At patch level \(n\), let \(A_B\) and \(\widetilde A_B\) denote the
exact stiffness matrix and its time-quadrature approximation on the
level-\((n+1)\) nodal grid of the enclosing square. The injection \(E\)
extends active nodal values by zero to this grid. The map \(P_L\)
takes hierarchical hat coefficients in the patch space of
Section~\ref{sec:ldomain} to nodal values on the same grid. Thus
\begin{equation}\label{eq:ldomain-projection}
  A_{\mathrm{full},L}=E^T A_B E,\qquad
  A_{\mathrm{SG},L}=P_L^T A_B P_L .
\end{equation}
These identities also hold with time quadrature.
On the full grid, \(W_L\) maps patch prewavelet coefficients to values
at the active nodes. We use the FFT to apply \(E^T\widetilde A_B E\)
and the exact diagonal of \(W_L^T E^T\widetilde A_B E W_L\) for
preconditioning.

On both grids we place the masks using local patch coordinates.
On \(D\), the boundary masks in the horizontal direction lie at \(x=0,1\),
so the support of a prewavelet may cross \(x=1/2\). We extend the
tangential prewavelets on \(I\) using the normal hat from
Section~\ref{sec:ldomain}. The full grid contains all tensor products
up to the finest level in each direction. Ordering the sparse-grid
basis functions by \(S,D,I\) gives the change-of-basis matrix
\begin{equation}\label{eq:patch-prewavelet-map}
  T_L=\operatorname{diag}(T_S,T_D,T_I).
\end{equation}
Each block maps prewavelet coefficients to hierarchical hat coefficients.
Since the level sets are downward closed, each change of basis preserves
the corresponding interior space. On the interface, \(T_I\) maps the
trace space onto itself. Thus \(T_L\) preserves the conforming patch
space. We change the basis in each block separately, but the stiffness
matrix couples all three.

We use shared stencils in the sparse-grid accuracy and timing tests.
The uncompressed matrix \(P_L^T\widetilde A_B P_L\) gives the reference
entries in \ref{app:operator-validation} and the loads corresponding
to the prescribed solutions in \ref{app:prewavelet-validation}.

We take 80 time nodes, \(T_0=2^{-24}/128\) and a tail tolerance of
\(10^{-8}\). In terms of the local interior levels \((\ell_x,\ell_y)\)
or the tangential level \(\ell\), the first sparse-grid level at which
a basis function appears is
\[
  g_i=
  \begin{cases}
  \ell_x+\ell_y-1, & S,\\
  \max(1,\ell_x-1)+\ell_y-1, & D,\\
  \ell, & I .
  \end{cases}
\]
We set \((\rho,p_0,\tau)=(0,4,10^{-7})\) for all pairs of
basis functions within and across \(S,D,I\).
For the geometric test in \eqref{eq:wavelet-geometric-tests},
we use the coordinates of the enclosing square and the
levels given in \ref{app:operator-validation}.

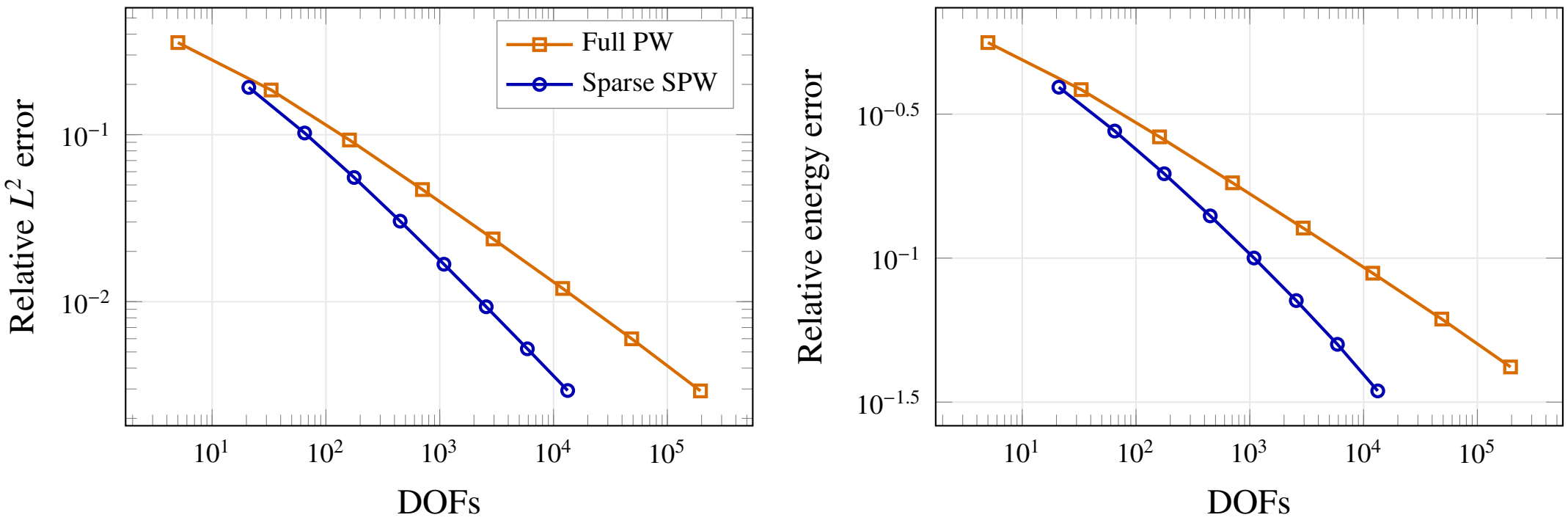
\begin{figure}[htbp]\centering
\begin{tikzpicture}
\begin{groupplot}[group style={group size=2 by 1,horizontal sep=1.65cm},
width=.44\textwidth,height=5.35cm,xmode=log,ymode=log,grid=major,grid style={gray!17},
tick label style={font=\scriptsize},label style={font=\small},insetlegend,legend pos=north east]
\nextgroupplot[xlabel={DOFs},ylabel={Relative $L^2$ error}]
\addplot[fullgrid] table[x=N,y=e2] {data/domain_l_fullpw.dat};
\addlegendentry{Full PW}
\addplot[sparsegrid] table[x=N,y=e2] {data/domain_l_sparse.dat};
\addlegendentry{Sparse SPW}
\nextgroupplot[xlabel={DOFs},ylabel={Relative energy error}]
\addplot[fullgrid] table[x=N,y=eA] {data/domain_l_fullpw.dat};
\addplot[sparsegrid] table[x=N,y=eA] {data/domain_l_sparse.dat};
\end{groupplot}
\end{tikzpicture}
\caption{Relative errors on the L-shaped domain against the full-grid solution at patch level 11. Each point represents one refinement level.}
\label{fig:ldomain-errors}
\end{figure}

Figure~\ref{fig:ldomain-errors} compares the numerical
results for patch levels 1--8 on the full grid and
2--9 on the sparse grid. We use prewavelets on both
grids. The reference is an independently computed full-grid nodal solution at patch level 11. We measure the $L^2$ difference with the consistent mass matrix and the energy difference with a 336-node reference FFT operator. Refining the full-grid reference from level 10 to 11 changes the solution by $5.123\times10^{-4}$ in relative $L^2$ norm and $1.580\times10^{-2}$ in relative energy norm. At sparse-grid level 9, we fix the screening parameters and use a PCG tolerance of $10^{-11}$. Increasing the number of time nodes from 80 to 336 changes the solution by $5.968\times10^{-10}$ in relative $L^2$ norm.

Table~\ref{tab:ldomain-cost} reports costs on the four finest tested levels of each grid. For full-grid level $n$ paired with sparse-grid level $n+1$, setup and one solve take less time on the full grid for $n=5$ and on the sparse grid for $n=6,7,8$. Sparse-grid level 9 and full-grid level 8 give relative $L^2$ errors of $2.937\times10^{-3}$ and $2.921\times10^{-3}$, respectively. At this accuracy the full grid has 14.7 times as many unknowns. Setup and one solve take 0.659~s on the sparse grid and 10.650~s on the full grid. The corresponding storage costs are 21.70 and 14.73~MiB.

\begin{table}[htbp]\centering\small
\setlength{\tabcolsep}{5pt}
\begin{tabular}{@{}rrrrrrrr@{}}\toprule
$n$ & DOFs & $e_2$ & Iter. & Setup (s) & Solve (s) & Total (s) & MiB\\\midrule
\multicolumn{8}{@{}l}{\emph{Sparse SPW, shared stencil}}\\
6 & 1\,089 & $1.676\times10^{-2}$ & 60 & 0.0617 & 0.0107 & 0.0739 & 2.38\\
7 & 2\,561 & $9.322\times10^{-3}$ & 75 & 0.0906 & 0.0322 & 0.124 & 5.55\\
8 & 5\,889 & $5.220\times10^{-3}$ & 87 & 0.166 & 0.0958 & 0.260 & 11.42\\
9 & 13\,313 & $2.937\times10^{-3}$ & 103 & 0.357 & 0.303 & 0.659 & 21.70\\
\midrule
\multicolumn{8}{@{}l}{\emph{Full PW, FFT}}\\
5 & 2\,945 & $2.375\times10^{-2}$ & 102 & 0.0259 & 0.027 & 0.0516 & 0.25\\
6 & 12\,033 & $1.199\times10^{-2}$ & 140 & 0.0226 & 0.205 & 0.229 & 0.95\\
7 & 48\,641 & $5.993\times10^{-3}$ & 190 & 0.0339 & 1.353 & 1.387 & 3.72\\
8 & 195\,585 & $2.921\times10^{-3}$ & 263 & 0.162 & 10.496 & 10.650 & 14.73\\
\bottomrule\end{tabular}
\caption{L-shaped domain, $s=1/2$ and $f=1$. The relative $L^2$ error $e_2$ uses the full-grid reference at patch level 11. Setup, one solve and their total are separate medians over three runs.}
\label{tab:ldomain-cost}
\end{table}
\FloatBarrier

\subsection{Unit cube}\label{sec:cube}\label{sec:cube-apriori}
On the unit cube, the spaces in \eqref{eq:trial-spaces} have dimensions
\(N_{\mathrm{full}}=(2^n-1)^3\) and \(N_{\mathrm{SG}}=2^{n-1}(n^2-n+2)-1\).
Our tests also include uniform full grids on which the number of
cells per direction is not a power of two.
For a full grid with $C=b2^j$ cells per direction, the one-dimensional basis consists of the interior nodal hats on the coarsest grid of $b$ cells and the prewavelets on each successive bisection. We take $b=2$ for dyadic grids and the odd part of $C$ otherwise. Both grids use eight logarithmic panels with eight Gauss nodes each, $T_0=2^{-18}/128$, $T_1\simeq146.842$ and tail tolerance $10^{-8}$. Sparse-grid levels 5--9 use $(\rho,p_0,\tau)=(0,3,10^{-5})$ throughout (Section~\ref{sec:apriori-wavelet}). The sparse-grid solve time includes recovery of the hierarchical hat coefficients.

We take the full-grid solution at level 8 computed with 72 time nodes
as the reference for \(e_2\). We evaluate the cross-mass matrix entries
exactly on the common refinement. The full-grid solutions at levels 7
and 8 differ by \(7.231\times10^{-3}\) in relative \(L^2\) norm.
At roughly 350 unknowns the sparse-grid error is less than half the
full-grid error (Table~\ref{tab:cube-errors}).

\begin{table}[htbp]\centering\small
\begin{tabular}{@{}rrrrrrr@{}}\toprule
$n$ & DOFs & $e_2$ & Iter. &
Setup (s) & Solve (s) & Total (s)\\\midrule
\multicolumn{7}{@{}l}{\emph{Sparse SPW, shared stencil}}\\
5 & 351 & $7.1129\times10^{-2}$ & 16 & 0.027 & 0.0009541 & 0.0285 \\
6 & 1\,023 & $4.0826\times10^{-2}$ & 16 & 0.04781 & 0.002186 & 0.04999 \\
7 & 2\,815 & $2.2925\times10^{-2}$ & 19 & 0.1452 & 0.008833 & 0.154 \\
8 & 7\,423 & $1.2582\times10^{-2}$ & 20 & 0.4763 & 0.02805 & 0.5044 \\
9 & 18\,943 & $7.6154\times10^{-3}$ & 21 & 1.625 & 0.08589 & 1.711 \\
\midrule
\multicolumn{7}{@{}l}{\emph{Full PW, FFT}}\\
3 & 343 & $1.6374\times10^{-1}$ & 12 & 0.01582 & 0.005115 & 0.0199 \\
4 & 3\,375 & $8.1565\times10^{-2}$ & 20 & 0.0149 & 0.01062 & 0.02516 \\
5 & 29\,791 & $3.9825\times10^{-2}$ & 23 & 0.02979 & 0.1037 & 0.1334 \\
6 & 250\,047 & $1.8485\times10^{-2}$ & 25 & 0.1541 & 0.8107 & 0.9623 \\
7 & 2\,048\,383 & $7.2313\times10^{-3}$ & 27 & 0.5828 & 6.719 & 7.301 \\
\bottomrule\end{tabular}
\caption{Cube, $s=1/2$ and $f=1$. Both grids use the 64-node time quadrature rule. Total time includes setup and one solve. Each timing column gives the median of three runs.}
\label{tab:cube-errors}
\end{table}

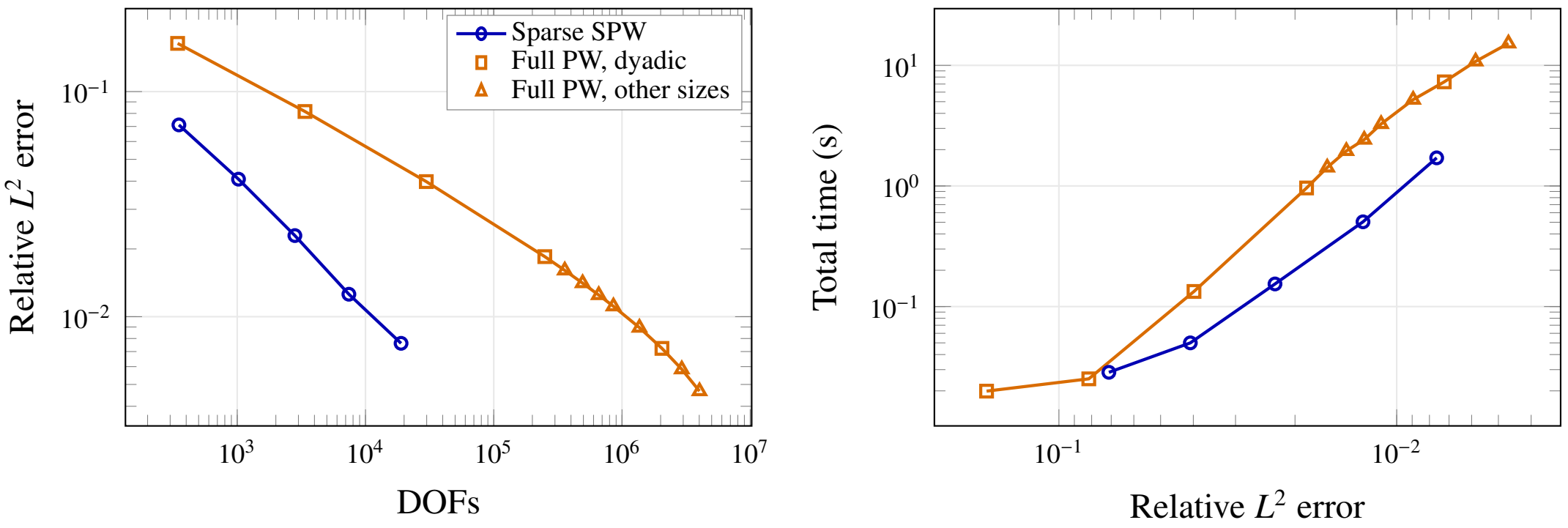
\begin{figure}[htbp]\centering
\begin{tikzpicture}
\newcommand{\cubefullplots}[2]{%
  \addplot[fullgrid,mark=none,forget plot]
    table[x=#1,y=#2] {data/domain_cube_full.dat};
  \addplot[fullgrid,only marks,restrict expr to domain={\thisrow{dyadic}}{1:1}]
    table[x=#1,y=#2] {data/domain_cube_full.dat};
  \addplot[fullgrid,only marks,mark=triangle,mark size=1.8pt,restrict expr to domain={\thisrow{dyadic}}{0:0}]
    table[x=#1,y=#2] {data/domain_cube_full.dat};
}
\begin{groupplot}[group style={group size=2 by 1,horizontal sep=1.65cm},
width=.44\textwidth,height=5.35cm,xmode=log,ymode=log,grid=major,grid style={gray!17},
tick label style={font=\scriptsize},label style={font=\small},filter discard warning=false,
insetlegend]
\nextgroupplot[xlabel={DOFs},ylabel={Relative $L^2$ error},legend image post style={xscale=.75},
  legend style={at={(.985,.985)},anchor=north east,nodes={inner xsep=1pt,inner ysep=.6pt}}]
\addplot[sparsegrid] table[x=N,y=e2] {data/domain_cube_sparse.dat};
\addlegendentry{Sparse SPW}
\cubefullplots{N}{e2}
\addlegendentry{Full PW, dyadic}
\addlegendentry{Full PW, other sizes}
\nextgroupplot[xlabel={Relative $L^2$ error},ylabel={Total time (s)},x dir=reverse]
\addplot[sparsegrid] table[x=e2,y=total] {data/domain_cube_sparse.dat};
\cubefullplots{e2}{total}
\end{groupplot}
\end{tikzpicture}
\caption{Unit cube. The relative $L^2$ error is measured against the level-8 full-grid solution. The orange line joins all uniform full-grid results in order of refinement. Squares mark 8, 16, 32, 64 and 128 cells per direction. Triangles mark 72, 80, 88, 96, 112, 144 and 160.}
\label{fig:cube-convergence}
\end{figure}

At relative $L^2$ errors of $1.26\times10^{-2}$ and $1.25\times10^{-2}$, sparse-grid level 8 uses $7\,423$ unknowns and the uniform full grid with 88 cells per direction uses $658\,503$ (Figure~\ref{fig:cube-convergence}). Setup and one solve take $0.5044$~s with Sparse SPW and $2.422$~s with Full PW, a speedup of $4.80$. The two solvers require $16.47$ and $56.68$~MiB of storage, respectively.

To compare the sparse-grid prewavelet solutions on each fixed space, we evaluate their energies in the same hierarchical hat coordinates. In these coordinates, \(\widetilde A_R\) and \(\bm u_R\) denote the unscreened stiffness matrix and solution with \(R\) time-quadrature nodes, and \(\bm v_{64}\) denotes the screened solution with 64 nodes. We measure the combined effect of quadrature and screening by
\begin{equation}\label{eq:screening-total-error}
 e_{\mathrm{comb}}=\frac{\|\bm v_{64}-\bm u_{138}\|_{\widetilde A_{138}}}
 {\|\bm u_{138}\|_{\widetilde A_{138}}}.
\end{equation}
At level 8, $e_{\mathrm{comb}}=3.650\times10^{-4}$ (Table~\ref{tab:cube-compression}). Varying the quadrature and screening separately in \ref{app:prewavelet-validation} shows that screening accounts for most of the observed difference.

\begin{table}[htbp]\centering\small
\setlength{\tabcolsep}{4pt}
\begin{tabular}{@{}rrrrrrrr@{}}\toprule
$n$ & DOFs & Pairs (\%) & Density (\%) &
Coefficients & Product (ms) & MiB & $e_{\mathrm{comb}}$\\\midrule
5 & 351 & 91.22 & 44.885 & 25\,002 & 0.02268 & 0.52 & $7.294\times10^{-5}$ \\
6 & 1\,023 & 76.23 & 22.459 & 93\,072 & 0.1186 & 1.94 & $1.436\times10^{-4}$ \\
7 & 2\,815 & 58.36 & 10.642 & 278\,525 & 0.3633 & 6.07 & $2.316\times10^{-4}$ \\
8 & 7\,423 & 41.38 & 4.890 & 689\,012 & 1.177 & 16.47 & $3.650\times10^{-4}$ \\
9 & 18\,943 & 27.45 & 2.196 & 1\,447\,295 & 3.547 & 40.58 & $4.717\times10^{-4}$ \\
\bottomrule\end{tabular}
\caption{Shared stencils on the cube. The Pairs column gives the percentage of candidates among all pairs \(i\le j\), including the diagonal. Density is the percentage of nonzero entries in the entire matrix. The Coefficients column gives the number of stored stencil coefficients, one per retained off-diagonal translation class. After warm-up, we timed seven batches of twelve products \(B_{\Gamma,\tau}\bm v\) and report the median of the seven mean times per product. Levels 5--9 use a 138-node reference solution in the same sparse space for the energy comparison.}
\label{tab:cube-compression}
\end{table}

At level 9, $1\,447\,295$ off-diagonal stencil coefficients represent a screened operator with $7\,881\,119$ nonzeros.

\subsection{Five-dimensional unit ball}\label{sec:ball5}
On $B_5=\{x\in\mathbb R^5:|x|<1\}$, write $x=r\omega$ with $r=|x|$ and $\omega\in S^4$. For $s=1/2$ and zero exterior data, the loads $1,x_1,x_5$ have exact solutions~\cite[Theorem~1]{dyda-power} (see also~\cite{getoor-1961} for $f=1$)
\begin{equation}\label{eq:ball5-solutions}
 u^{(1)}=\tfrac38(1-r^2)_+^{1/2},\qquad
 u^{(x_j)}=\tfrac5{16}x_j(1-r^2)_+^{1/2},\qquad j=1,5 .
\end{equation}
The two linear loads and their exact solutions are related by a rotation. Their polar representations involve different numbers of angles, since $x_1=r\cos\theta_1$ and $x_5=r\sin\theta_1\sin\theta_2\sin\theta_3\sin\varphi$. Comparing their errors tests how the accuracy of the polar discretization depends on the orientation of the load.

\paragraph{Polar sparse space}
We use piecewise linear hats in $r$, the three polar variables $z_j=\theta_j/\pi$ ($1\le j\le3$), and the periodic azimuth $z_4=\varphi/(2\pi)$. Level $\ell\ge0$ uses the odd nodes of the mesh of width $2^{-(\ell+1)}$. Level zero also includes $1-r$ in radius, $1$ and $2z_j-1$ in each polar variable $z_j$, and $1$ in azimuth. At sparse-grid level $b\ge0$, we retain tensor products with $\ell_r+\sum_{j=1}^4\ell_j\le b$, where $\ell_r,\ell_j$ are the levels in $r,z_j$, respectively. If an angular factor is nonconstant, we use interior hats
in the radial variable and in all polar variables that precede
that angle. This gives each basis function a unique value at
the origin and at each pole. All radial factors vanish at $r=1$.

At $b=6$, the sparse grid has $34\,303$ unknowns. With the
same 128 intervals in each coordinate direction, the full
tensor grid would have $33\,302\,643\,327$ unknowns after
merging coincident nodes at the origin and the poles.
Storing a single double-precision vector would require
$248.1$~GiB.

\paragraph{Stiffness matrix-vector product}
At level 6, storing the sparse-grid stiffness matrix in dense
form would require about 1.18 billion entries. We compute the
matrix-vector product in each CG iteration without assembling
the matrix.

We divide the input and output vectors into blocks and arrange
each block as a small matrix. The rows correspond to the radial variable
and the first polar angle, and the columns to the other three
angles. A spherical harmonic expansion separates these two groups
of variables. We can thus compute the contribution of an input
block to an output block by multiplying small matrices and adding
the results.

Grouping the spherical harmonics in the last three angles by
degree, from 0 to 320, gives a sum of 321 matrix products per
block pair. Before the first iteration, we compress
each sum by approximating it with fewer terms.

At level 6, each block pair requires at most 74 terms after
compression. The data for the matrix-vector
product occupy $132.2$~MiB, and one product takes $4.266$~ms
(Table~\ref{tab:ball5-performance}). See~\ref{app:ball5-matrix-free}
for the partition into blocks and the compression method.

\paragraph{Accuracy and cost}
We also use the symmetry of the loads and their solutions.
For example, under the reflection $x_1\mapsto -x_1$, the constant
load $1$ remains unchanged while the load $x_1$ changes sign.
As \eqref{eq:ball5-solutions} shows, each solution has the same
parity as its load. For each load, we solve the linear system in the corresponding
reflection subspace using Jacobi-preconditioned CG. We start
from zero and set the relative residual tolerance to
$2\times10^{-7}$. We check that residual in the full space and evaluate the $L^2$ error against \eqref{eq:ball5-solutions} by independent integration.

We use up to eight CPU workers and single-threaded BLAS.
At each level, we start a new process and warm up the
matrix-vector multiplication routine before timing setup.
We time five batches of four matrix-vector products on the
full space and report the median of the five average times
per product. Solve times start once the subspace map and schedule are ready and include coefficient recovery.

\begin{table}[htbp]\centering\small
\setlength{\tabcolsep}{3pt}
\begin{tabular}{@{}rrrrrrrrrr@{}}\toprule
 & & \multicolumn{3}{c}{Relative $L^2(B_5)$ error}
 & \multicolumn{2}{c}{PCG for $f=1$}
 & \multicolumn{3}{c}{Matrix-free operator}\\
\cmidrule(lr){3-5}\cmidrule(lr){6-7}\cmidrule(lr){8-10}
$b$ & DOFs & $1$ & $x_1$ & $x_5$ &
Iter. & Solve (s) & Setup (s) &
$\widetilde A_b v$ (ms) & MiB\\\midrule
0 & 9 & $3.026\times10^{-1}$ & $4.766\times10^{-1}$ & $1.000\times10^{0}$ & 6 & 0.0007321 & 1.843 & 0.1555 & 0.001072 \\
1 & 51 & $1.992\times10^{-1}$ & $2.942\times10^{-1}$ & $5.132\times10^{-1}$ & 39 & 0.005676 & 1.557 & 0.1638 & 0.007439 \\
2 & 231 & $1.142\times10^{-1}$ & $1.611\times10^{-1}$ & $3.082\times10^{-1}$ & 204 & 0.03332 & 1.679 & 0.1618 & 0.04958 \\
3 & 911 & $6.211\times10^{-2}$ & $8.528\times10^{-2}$ & $1.706\times10^{-1}$ & 860 & 0.1775 & 1.762 & 0.2342 & 0.3524 \\
4 & 3\,263 & $3.295\times10^{-2}$ & $4.457\times10^{-2}$ & $9.083\times10^{-2}$ & 1\,957 & 0.4407 & 2.441 & 0.3062 & 2.564 \\
5 & 10\,879 & $1.724\times10^{-2}$ & $2.315\times10^{-2}$ & $4.759\times10^{-2}$ & 4\,521 & 1.506 & 5.006 & 0.7489 & 18.59 \\
6 & 34\,303 & $8.950\times10^{-3}$ & $1.198\times10^{-2}$ & $2.475\times10^{-2}$ & 11\,785 & 15.55 & 16.47 & 4.266 & 132.2 \\
\bottomrule\end{tabular}
\caption{Polar sparse finite elements on $B_5$ for $s=1/2$. The three loads share one setup. The $\widetilde A_b v$ column gives the time to apply the
compressed stiffness matrix once on the entire sparse space.
Storage includes the factors, the sparse change-of-basis matrix
and the block multiplication schedule.}
\label{tab:ball5-performance}
\end{table}

For all three loads the relative $L^2$ errors decrease with mesh refinement (Table~\ref{tab:ball5-performance}). At $b=0$ reflection leaves every azimuthal basis function unchanged, so the discrete load for $x_5$ is zero. At $b=6$, the error for the load $x_5$ is still about twice
the error for $x_1$. All three loads share the same setup.
The solve times for $1,x_1,x_5$ are $15.55$, $2.590$ and
$0.143$~s, respectively.

\section*{Data and code availability}
Code and experimental results are available at {\urlstyle{same}\url{https://github.com/hyhq0411/fractional-laplacian-prewavelets}}.

\section*{Declaration of AI use}
During the preparation of this work, the authors used GPT-6.3 Astra (OpenAI) to polish the writing,
generate numerical codes, and conduct computational experiments. The authors reviewed and
edited all generated output and take full responsibility for the content of the paper.

\appendix
\renewcommand{\thetheorem}{\Alph{section}.\arabic{theorem}}
\section{Construction and numerical verification of the discrete operators}
\label{app:implementation}\label{app:validation}

\subsection{Time quadrature and the transfer to the enclosing square}\label{app:operator-validation}
\paragraph{Direct integration of the singular kernel}
Table~\ref{app-tab:duffy} compares \(\widetilde A\) in
\eqref{eq:discrete-heat} with \(A_{\rm D}\) obtained by applying
order-16 regularized Duffy quadrature to \eqref{eq:energy}.
The differences include the spatial quadrature error in \(A_{\rm D}\).
\begin{table}[htbp]\centering\small
\begin{tabular}{@{}lrrr@{}}\toprule
Mesh&\(s=0.25\)&\(s=0.50\)&\(s=0.75\)\\\midrule
Square, full-grid level 2&\(1.283\times10^{-7}\)&\(3.683\times10^{-6}\)&\(3.141\times10^{-5}\)\\
L-shaped domain, patch level 1&\(6.223\times10^{-8}\)&\(4.227\times10^{-6}\)&\(2.546\times10^{-5}\)\\
\bottomrule\end{tabular}
\caption{Relative Frobenius difference \(\|\widetilde A-A_{\rm D}\|_{\rm F}/\|\widetilde A\|_{\rm F}\) between time quadrature and Duffy quadrature.}
\label{app-tab:duffy}
\end{table}

\paragraph{Transfer on the L-shaped domain}
To check the patch operator independently, we use
\(P_L^{\mathsf T}\widetilde A_B P_L\) from \eqref{eq:ldomain-projection}.
We apply \(P_L\) by mapping the local hats to the enclosing square.
We write the levels before the semicolon and the odd node indices
after it. The maps for the two patches and their interface are
\[
\begin{aligned}
 S:\quad &(\ell_x,\ell_y\,;\,i,j) &&\longmapsto (\ell_x+1,\ell_y+1\,;\,i,j+2^{\ell_y}),\\
 D:\quad &(\ell_x,\ell_y\,;\,i,j) &&\longmapsto (\ell_x,\ell_y+1\,;\,i,j),\\
 I:\quad &(\ell\,;\,i)             &&\longmapsto (\ell+1,1\,;\,i,1).
\end{aligned}
\]
Successive bisection gives the nodal values in \(O(N_B)\) operations,
where \(N_B=(2^{n+1}-1)^2\). We compared these values with those
obtained by direct evaluation at levels 3 and 4 (65 and 177 unknowns,
respectively). The largest relative difference was \(5.029\times10^{-16}\).
The comparison included the interface trace, the zero extension and
the hats on \(D\) whose supports cross \(x=1/2\).
For each order in Table~\ref{app-tab:duffy}, we applied the same
screening rule to the projected FFT matrix and the directly assembled
patch matrix. The relative difference between the two matrices after
screening was at most \(1.205\times10^{-15}\).

\subsection{Verification of the screened prewavelet operators}\label{app:prewavelet-validation}
\paragraph{Assembly and matrix-free multiplication}
At level 9 we multiplied the assembled matrix by each of four random
vectors and computed the same products using shared stencils.
The largest relative difference in the Euclidean norm was
\(7.19\times10^{-16}\) on the L-shaped domain and \(6.46\times10^{-16}\)
on the cube. On the L-shaped domain we also repeated the test with
nonzero input in just one of the three blocks \(S,D,I\) at a time.
In each case we checked all three output blocks.

On the cube, we compared the level-4 assembled matrix
with the projection of the full-grid FFT matrix. Their relative
difference in the Frobenius norm was \(1.624\times10^{-14}\) before
screening and \(1.674\times10^{-14}\) after screening.

At level 9 we evaluated the integrals directly for each pair of
levels and compared the results with those obtained from the recurrence in
Lemma~\ref{lem:dyadic}. The two methods produced matrices with the
same sparsity pattern. The relative differences in the Frobenius
norm were \(4.351\times10^{-16}\) on the L-shaped domain and
\(7.239\times10^{-16}\) on the cube.

\paragraph{Recovery of a prescribed discrete solution}
On each sparse grid we construct the unscreened reference matrix
\(\widetilde A_{\rm ref}^{\rm SG}\) in the hierarchical hat basis,
using a finer time quadrature rule in \eqref{eq:discrete-heat}.
On the L-shaped domain we also use \eqref{eq:ldomain-projection}.
We draw three independent standard Gaussian vectors \(\bm z_*\) in
normalized prewavelet coordinates. For each vector we compute
\(\bm c=Q_{\rm pw}\bm z_*\) and \(\bm b=\widetilde A_{\rm ref}^{\rm SG}\bm c\).
We solve \(B_{\Gamma,\tau}\bm z_\Delta=Q_{\rm pw}^{\mathsf T}\bm b\)
as in Section~\ref{sec:combined-compression} and measure the relative
energy error
\[
 e_{\rm rec}=
 \frac{\|Q_{\rm pw}\bm z_\Delta-\bm c\|_{\widetilde A_{\rm ref}^{\rm SG}}}
      {\|\bm c\|_{\widetilde A_{\rm ref}^{\rm SG}}}.
\]
Table~\ref{app-tab:finest-prewavelets} reports the largest error for each planar test. On the cube the maximum over levels 5--8, with three loads per level, was \(1.089\times10^{-4}\).
\begin{table}[htbp]\centering\small
\begin{tabular}{@{}lrrr@{}}\toprule
Domain&\(s\)&DOFs&\(\max e_{\rm rec}\)\\\midrule
Square&0.25&45\,057&\(1.277\times10^{-4}\)\\
Square&0.50&45\,057&\(1.211\times10^{-4}\)\\
Square&0.75&45\,057&\(6.275\times10^{-5}\)\\
L-shaped domain&0.50&13\,313&\(9.859\times10^{-5}\)\\
\bottomrule\end{tabular}
\caption{Maximum relative energy error over three manufactured loads on the finest sparse grid tested in each domain.}
\label{app-tab:finest-prewavelets}
\end{table}

\paragraph{Time quadrature and screening on the cube}
For \(f=1\), we separate the effects of time quadrature and screening
in \eqref{eq:screening-total-error} using the relative energy differences
\[
 e_{\rm heat}=\frac{\|\bm u_{64}-\bm u_{138}\|_{\widetilde A_{138}}}{\|\bm u_{138}\|_{\widetilde A_{138}}},
 \qquad
 e_{\rm wave}=\frac{\|\bm v_{64}-\bm u_{64}\|_{\widetilde A_{64}}}{\|\bm u_{64}\|_{\widetilde A_{64}}}.
\]
Here and in Table~\ref{tab:cube-compression}, we compute
\(\bm v_{64}\) by PCG with a zero initial guess and a tolerance of \(10^{-11}\).
We use \(\bm v_{64}\) as the initial guess for \(\bm u_{64}\) and \(\bm u_{138}\), with tolerances
of \(10^{-12}\) and \(2\times10^{-14}\), respectively.
At level 8, we obtain
\(e_{\rm heat}=1.694\times10^{-9}\) and
\(e_{\rm wave}=3.650\times10^{-4}\).
Screening accounts for most of the combined difference
in Table~\ref{tab:cube-compression}.

\subsection{Fourier--Mellin factors and local compression on the five-dimensional unit ball}\label{app:ball5-matrix-free}

\paragraph{Radial matrices}
Two points \(r\omega,r'\omega'\) in the ball have squared distance
\(|r\omega-r'\omega'|^2=r^2+(r')^2-2rr'\,\omega\cdot\omega'\).
We use spherical harmonics on \(S^4\) to separate the angular variables
coupled by \(\omega\cdot\omega'\) and Fourier--Mellin quadrature
for the radial integrals. Write
\(\Phi_i(r,\omega)=R_{i_r}(r)\Psi_i(\omega)\) with \(R_{i_r}(r)=0\)
for \(r>1\). Let \(\{Y_{km}\}_m\) be a real orthonormal basis of
degree \(k\) spherical harmonics on \(S^4\) with respect to surface
measure. The angular coefficients and radial transforms are
\[
 h_{i,km}=\langle\Psi_i,Y_{km}\rangle_{S^4},\qquad
 \mathcal R_a(\xi)=\int_0^1 r^{1+\mathrm{i}\xi}R_a(r)\,dr
 =\int_{-\infty}^0 e^{\mathrm{i}\xi y}e^{2y}R_a(e^y)\,dy .
\]
The substitution \(y=\log r\) in the last equality expresses the Mellin transform as a Fourier transform. For \(s=1/2\), we use the cylindrical multiplier
in~\cite[Theorem~1.1]{delatorre-gonzalez} to obtain
\begin{align}
 a(\Phi_i,\Phi_j)
 &=\sum_{k=0}^\infty G_k(i_r,j_r)\sum_m h_{i,km}h_{j,km},\label{eq:ball5-mellin}\\
 G_k(a,a')&=\frac{2}{\pi}\int_0^\infty
 \left|\frac{\Gamma((k+3+\mathrm{i}\xi)/2)}{\Gamma((k+2+\mathrm{i}\xi)/2)}\right|^2
 \operatorname{Re}\!\left(\mathcal R_a(\xi)\overline{\mathcal R_{a'}(\xi)}\right)\,d\xi .\notag
\end{align}
At each positive knot \(t\), we denote the jump in the derivative
of the zero-extended radial factor by
\([R'_a]_t=R'_a(t^+)-R'_a(t^-)\).
Integrating by parts twice, we obtain
\[
 \mathcal R_a(\xi)=
 \frac{\sum_{t>0}[R'_a]_t\,t^{3+\mathrm{i}\xi}}{(2+\mathrm{i}\xi)(3+\mathrm{i}\xi)} .
\]
We evaluate \(G_k\) by the trapezoidal rule on \([0,16\,384]\) with spacing \(1/8\). The degree \(k\) enters only in the multiplier, so we compute the radial transforms once for all degrees.

\paragraph{Separation of the angular variables}
Let \(\omega=(\cos\theta_1,\sin\theta_1\,\eta)\), where \(\eta\in S^3\).
We index \(R_a(r)H_j(\theta_1)\psi_\alpha(\eta)\) by \(i=(p,\alpha)\)
with \(p=(a,j)\). The degree \(k\) spherical harmonics on \(S^4\)
have the separated form~\cite{dai-xu}
\[
 Y_{k,(q,\nu)}(\omega)=Z_{kq}(\theta_1)Y^{(3)}_{q\nu}(\eta),\qquad
 Z_{kq}(\theta)\propto(\sin\theta)^q C_{k-q}^{q+3/2}(\cos\theta),\qquad 0\le q\le k .
\]
The functions \(Y^{(3)}_{q\nu}\) form a real orthonormal basis of
degree \(q\) harmonics on \(S^3\) with respect to surface measure.
We normalize the Gegenbauer factor \(Z_{kq}\) in
\(L^2((0,\pi),\sin^3\theta\,d\theta)\). For \(m=(q,\nu)\) we obtain
\[
 h_{i,km}=P_{kq}(H_j)\langle\psi_\alpha,Y^{(3)}_{q\nu}\rangle_{S^3},
 \qquad P_{kq}(H)=\int_0^\pi H(\theta)Z_{kq}(\theta)\sin^3\theta\,d\theta .
\]
We insert this product into \eqref{eq:ball5-mellin}, truncate at
\(K=320\) and group terms by \(q\) to obtain the uncompressed matrix
\begin{align*}
 (A_b)_{(p,\alpha),(p',\beta)}
   &=\sum_{q=0}^{K}F_q(p,p')L_q(\alpha,\beta),\\
 F_q((a,j),(a',j'))&=\sum_{k=q}^K G_k(a,a')P_{kq}(H_j)P_{kq}(H_{j'}),\\
 L_q(\alpha,\beta)&=\sum_\nu
  \langle\psi_\alpha,Y^{(3)}_{q\nu}\rangle_{S^3}
  \langle\psi_\beta,Y^{(3)}_{q\nu}\rangle_{S^3}.
\end{align*}
We compute the angular moments by integrating over one angle at a
time. For each angle we divide the integration interval into
\(2^{b+1}\) panels and use \(24+\lfloor 2K/2^{b+1}\rfloor\)
Gauss--Legendre points on each panel.

\paragraph{Reflection subspaces and rectangular blocks}
For \(1\le j\le4\), we replace each pair of basis functions
interchanged by \(z_j\mapsto1-z_j\) with their normalized sum
and difference. This orthogonal change of basis splits the space into
subspaces of fixed parity. If \(H(\pi-\theta)=(-1)^\epsilon H(\theta)\), \(\epsilon\in\{0,1\}\),
the parity of the Gegenbauer polynomials gives \(P_{kq}(H)=(-1)^{k-q+\epsilon}P_{kq}(H)\).
Only \(k=q+\epsilon,q+\epsilon+2,\ldots\) can contribute.
We test the other polar angles in the same way.

In each subspace, we arrange the coefficients of \(\bm v\) in an array.
The row index \(p\) corresponds to \((r,\theta_1)\) and the column
index \(\alpha\) to \((\theta_2,\theta_3,\varphi)\).
Rows with the same admissible columns form a rectangular block.
Let \(V_J\) be the coefficient matrix of source block \(J\).
For a target block \(I\), we restrict \(F_q\) to the row indices
of \(I\) and \(J\) and \(L_q\) to their column indices.
This gives \(F_q^{IJ}\) and \(L_q^{IJ}\), respectively.
The degree \(q\) harmonics on \(S^3\) contribute \(F_q^{IJ}V_J(L_q^{IJ})^{\mathsf T}\).

\paragraph{Local Kronecker compression}
Rearranging the block with row index \((p,p')\) and column
index \((\alpha,\beta)\)~\cite{vanloan-pitsianis} gives
\[
  C_{IJ}=\sum_{q=0}^K \operatorname{vec}(F_q^{IJ})
  \operatorname{vec}(L_q^{IJ})^{\mathsf T}.
\]

Here \(\operatorname{vec}\) stacks the columns of a matrix.
We compute the singular value decomposition of \(C_{IJ}\) using
reduced factorizations of the matrices with columns
\(\operatorname{vec}(F_q^{IJ})\) and \(\operatorname{vec}(L_q^{IJ})\).
For symmetric factors in diagonal blocks, we vectorize one triangle
and weight off-diagonal entries by \(\sqrt2\) to preserve the
Frobenius inner product.

With the singular values \(\sigma_j\) in descending order, we take
the smallest \(r_{IJ}\) satisfying \(\sum_{j>r_{IJ}}\sigma_j^2\le10^{-20}\sum_j\sigma_j^2\).
For each retained \(\sigma_j\), we scale the left and right singular
vectors by \(\sqrt{\sigma_j}\) and reshape them into the matrices
\(\widehat F_j^{IJ}\) and \(\widehat L_j^{IJ}\), respectively. We then approximate the contribution of \(J\) to \(I\) by
\begin{equation}\label{eq:ball5-block-action}
 \sum_{q=0}^{320} F_q^{IJ} V_J (L_q^{IJ})^{\mathsf T}
 \approx
 \sum_{j=1}^{r_{IJ}}\widehat F_j^{IJ} V_J(\widehat L_j^{IJ})^{\mathsf T}.
\end{equation}
Summing the right-hand side over \(J\) gives block \(I\) of
\(\widetilde A_b\bm v\). Interchanging \(I\) and \(J\) transposes the stiffness block.

Rearrangement and orthogonal changes of basis preserve the Frobenius norm,
so the relative compression error in each block is at most \(10^{-10}\).
For fixed quadrature and angular cutoff, summing the squared errors
over disjoint blocks gives, in exact arithmetic,
\[
 \|\widetilde A_b-A_b\|_{\rm F}\le10^{-10}\|A_b\|_{\rm F}.
\]
At \(b=6\), the 88 rectangular blocks form 300 distinct block pairs.
The largest retained rank is 74. From the discarded singular values
we obtain a relative Frobenius error of \(3.931\times10^{-11}\).

\paragraph{Azimuthal Fourier modes}
With the first four indices fixed, we expand the nodal values of the
periodic piecewise linear azimuthal function in a real Fourier basis. For two meshes with \(m,m'\) nodes, let \(g=\gcd(m,m')\).
Rotating both meshes through \(2\pi/g\) leaves the meshes and the
pairing \(L_q\) unchanged. Thus frequencies \(h,h'\) can couple only
if \(h'\equiv\pm h\pmod g\). The zero mode couples only to itself.
On dyadic meshes the frequencies in each admissible nonzero pair have
the same largest power-of-two divisor. Grouping by this divisor gives an exact
block decomposition of the right factors. By linearity, compression
preserves this structure. We use a sparse matrix to convert the hat coefficients to nodal
Fourier coordinates. After the block multiplication, we apply the
transpose of this matrix to the resulting vector. At \(b=6\), the
dense block contractions take \(7.796\times10^7\) multiply-adds per
matrix-vector product.

\paragraph{Independent radial and angular checks}
We check the radial integrals using Jacobi moments.
For a fixed spherical harmonic degree \(k\), we set \(\beta=k+3/2\)
and compute
\[
 m_{an}=\int_0^1 R_a(r)\,r^{k+4}P_n^{(s,\beta)}(2r^2-1)\,dr .
\]
For \(s=1/2\), we truncate the Jacobi expansion at degree \(N\)
and use the resulting sum as the reference value for the
pairing~\cite[Theorem~3]{dyda-ball}
\[
 \sum_{n=0}^{N}d_n^2m_{an}m_{a'n},\qquad
 d_n=\sqrt{2\,4^s(2n+s+\beta+1)}\,\frac{\Gamma(n+\beta+s+1)}{\Gamma(n+\beta+1)} .
\]
We substitute \(r=\sin\theta\), split the integral at the radial knots
and evaluate the Jacobi polynomials by recurrence. On each test space
\(E\) we compare the quadratic forms using
\[
 \varepsilon_E=\sup_{\bm v\in E\setminus\{0\}}
 \frac{|\bm v^{\mathsf T}(A_{\rm test}-A_{\rm ref})\bm v|}
      {\bm v^{\mathsf T}A_{\rm ref}\bm v}.
\]
On the 128-dimensional radial subspace at \(b=6\), we obtain
\(\varepsilon_E=2.848\times10^{-4}\) for the compressed operator,
using the Jacobi expansion of degree 8192 as the reference.

For the angular check, \(E\) is spanned by three level-6 hats in the
first polar angle and two mixed radial--angular hats. We fix the radial
quadrature and use the degree-960 zonal expansion as the reference.
As we raise the angular cutoff from 320 to 640,
\(\varepsilon_E\) falls from \(2.182\times10^{-2}\) to \(2.739\times10^{-3}\).

\end{document}